\documentclass[11pt,letterpaper]{article}
\usepackage[T1]{fontenc}
\usepackage{lmodern}
\usepackage{amsmath,amsthm,amssymb}
\usepackage{esint}
\usepackage[margin=1.05in]{geometry}
\usepackage{microtype}
\usepackage{fancyhdr}
\usepackage{xcolor}
\definecolor{paperlink}{RGB}{0,0,114}
\usepackage{hyperref}
\hypersetup{colorlinks=true,bookmarksnumbered=true,linkcolor=paperlink,
  citecolor=paperlink,urlcolor=paperlink,pdfstartview=Fit,
  pdftitle={Concentration of entropy productions for the planar eikonal equation},
  pdfauthor={Zhong Tan, Yucong Wang, Yunshun Wu},
  pdfsubject={The Aviles-Giga limit and the jump set of a divergence-free unit field},
  pdfkeywords={Eikonal equation, Aviles-Giga energy, entropy production, rectifiability}}
\numberwithin{equation}{section}
\newtheorem{mainthm}{Theorem}

\newtheorem{theorem}{Theorem}[section]
\newtheorem{proposition}[theorem]{Proposition}
\newtheorem{lemma}[theorem]{Lemma}
\newtheorem{corollary}[theorem]{Corollary}
\theoremstyle{remark}

\newcommand{\R}{\mathbb R}
\newcommand{\T}{\mathbb T}
\newcommand{\Sone}{\mathbb S^1}
\newcommand{\HH}{\mathcal H^1}
\newcommand{\LL}{\mathcal L}
\newcommand{\MM}{\mathcal M}
\newcommand{\cQ}{\mathcal Q}
\newcommand{\cR}{\mathcal R}
\newcommand{\res}{\mathbin{\llcorner}}
\newcommand{\ind}{\mathbf 1}
\newcommand{\loc}{\mathrm{loc}}
\newcommand{\pp}{_{\#}}
\newcommand{\osc}{\operatorname{osc}}
\newcommand{\supp}{\operatorname{supp}}
\newcommand{\dist}{\operatorname{dist}}
\newcommand{\sgn}{\operatorname{sgn}}
\newcommand{\Lip}{\operatorname{Lip}}
\newcommand{\Div}{\operatorname{div}}
\newcommand{\avg}{\fint}
\newcommand{\eps}{\varepsilon}
\newcommand{\dd}{\,d}
\newcommand{\muf}{\mu_\Phi}
\newcommand{\ex}{\mathbf e_1}
\newcommand{\ey}{\mathbf e_2}
\newcommand{\arxiv}[1]{\href{https://arxiv.org/abs/#1}{arXiv:#1}}
\title{Concentration of entropy productions\\for the planar eikonal equation}
\author{Zhong Tan\qquad Yucong Wang\qquad Yunshun Wu}
\date{}
\begin{document}
\maketitle
\begin{abstract}
We study the concentration of entropy productions for divergence-free unit vector fields in the plane. Assuming that 2 fixed Jin--Kohn entropy productions are locally finite Radon measures, we prove the jump formula for every entropy with Lipschitz continuous derivative. This establishes the concentration part of the conjecture of De Lellis and Otto. No single fixed entropy suffices, even if its production vanishes. A fourth-order estimate and 2 angular harmonics determine the direction of a possible diffuse part. Comparing chords of ordered curves then rules out diffuse production. We identify the local weak limit of the normalized cubic increment measures uniformly in the direction of translation. For increments of size at most a fixed threshold, we take the upper limit of their normalized cubic mass on compact sets as the translation tends to zero. This upper limit vanishes with the threshold, at a rate that can be arbitrarily slow. For exponents strictly between 1 and 3, we characterize local Besov regularity in terms of jump sizes. Local bounded variation is equivalent to local integrability of the jump size along the jump set.
\end{abstract}



\section{Introduction}\label{sec:intro}
Consider the planar eikonal system
\begin{equation}\label{eq:eikonal}
 \begin{cases}
 |m|=1 &\text{a.e. in }\Omega,\\
 \Div m=0 &\text{in }\mathcal D'(\Omega)\,.
 \end{cases}
\end{equation}
Here~$\Omega\subset\R^2$ is a bounded open set and~$m\in L^\infty(\Omega;\Sone)$ is the unknown vector field. We denote by~$R$ the counterclockwise rotation through~$\pi/2$. Locally we can write~$m=R\nabla u$, where~$u$ satisfies~$|\nabla u|=1$ almost everywhere. We impose no boundary condition on~$m$.

The system~\eqref{eq:eikonal} arises in the study of the Aviles--Giga energy
\begin{equation}\label{eq:energy}
 \int_\Omega\left(\eps|D^2u|^2+\frac{(1-|\nabla u|^2)^2}{\eps}\right)\dd x\,,\qquad \eps>0\,.
\end{equation}
Aviles and Giga~\cite{AG} proved lower semicontinuity of the cubic jump energy for unit gradient fields of bounded variation. Jin and Kohn~\cite{JK} used entropies to obtain asymptotically sharp lower bounds for~\eqref{eq:energy} in certain domains with prescribed boundary data.

Let~$\T=\R/(2\pi\mathbb Z)$ and~$e_\theta=(\cos\theta,\sin\theta)$. We call a map~$\Phi\in C^{1,1}(\Sone;\R^2)$ an entropy if
\begin{equation}\label{eq:entropy}
 \frac{d}{d\theta}\Phi(e_\theta)=a(\theta)Re_\theta\,
\end{equation}
for some Lipschitz function~$a$ on~$\T$. Necessarily~$\int_\T a(\theta)Re_\theta\dd\theta=0$. Conversely, this condition gives a periodic primitive, unique up to a constant. The entropy production associated with~$\Phi$ is the distribution~$\muf=\Div\Phi(m)$. For smooth solutions of~\eqref{eq:eikonal}, the chain rule gives~$\muf=0$.

For weak solutions with locally finite productions for all smooth entropies, De Lellis and Otto~\cite{DLO} proved the jump formula on a countably rectifiable set. Each production vanishes on every set of finite length in the complement. Part~$(\mathrm{d}')$ of their conjecture asserts that the diffuse part of each production, namely its restriction to the entire complement, vanishes.

In part~$(\mathrm{b}')$ they conjectured that~$\HH$-almost every point outside the jump set is a Lebesgue point of~$m$. In a preprint, De~Nitti~\cite{DN} gave a counterexample in which a set of non-Lebesgue points off the jump set has infinite length but carries no mass for any smooth entropy production.

Ghiraldin and Lamy~\cite{GL} related local finiteness of all~$C^2$ entropy productions to the critical regularity~$B^{1/3}_{3,\infty,\loc}$ and asked whether controlling the total variation of the two Jin--Kohn productions suffices for the same regularity. Lorent and Peng~\cite{LP} proved a factorization formula under local~$L^p$ bounds on all~$C^2$ entropy productions for~$p>1$ or on the two Jin--Kohn productions for~$p\ge4/3$. Lamy, Lorent, and Peng~\cite{LLP} proved vortex rigidity on bounded simply connected~$C^2$ domains when the field extends as the unit tangent in an outer boundary layer and both Jin--Kohn productions are square integrable on the enlarged domain. They also obtained~$B^{1/3}_{3p,\infty,\loc}$ regularity under~$W^{1,1}$ regularity near the boundary and~$L^p$ bounds on all odd~$C^2$ entropy productions for~$1<p\le2$.

Marconi~\cite{Mar} studied the angular structure of the kinetic measure and its Lagrangian representation. Lamy and Marconi~\cite{LM} proved concentration for entropies that are odd up to a constant if~$m\in B^{1/p}_{p,\infty}$ with~$1\le p<3$, with the regularity condition at~$p=1$ defined using first differences. For~$2<p<3$ their small-angle estimate contains the factor~$\delta^{3-p}$. At~$p=3$ this factor gives no decay as~$\delta\downarrow0$.

Does local finiteness of the two Jin--Kohn productions imply concentration for every entropy? Does the same conclusion follow from a single fixed entropy? Can arbitrarily small increments contribute to the limit of the normalized cubic increment measures? How does the integrability of the jump size determine the regularity of the field?

Let~$J_m$ denote the approximate jump set of~$m$. At~$x\in J_m$ the traces~$m^\pm$ are distinct and the unit normal~$n$ points from the minus side to the plus side. The mean deviations from~$m^\pm$ on the half-balls~$\{\pm(y-x)\cdot n>0\}\cap B_r(x)$ tend to zero as~$r\downarrow0$. We write~$[F]=F(m^+)-F(m^-)$ and~$\ell=|m^+-m^-|$. Rescaling~\eqref{eq:eikonal} at a jump gives~$[m]\cdot n=0$.

For~$w=(w_1,w_2)\in\Sone$, we normalize the Jin--Kohn entropies~\cite{GL,JK} by
\begin{equation}\label{eq:35}
 A(w)=-\frac13(w_2^3,w_1^3),\qquad
 B(w)=\left(\frac{w_1}{2}-\frac{w_1^3}{3},-\frac{w_2}{2}+\frac{w_2^3}{3}\right)\,.
\end{equation}
Their coefficients in~\eqref{eq:entropy} are~$\sin(2\theta)/2$ and~$-\cos(2\theta)/2$. The fluxes in~\cite{GL} are~$-4A$ and~$-4B$ on~$\Sone$. We write~$\nu=|M|$ for the Euclidean total variation of~$M=(\mu_A,\mu_B)$.

\begin{mainthm}[Concentration]\label{thm:A}
Suppose that~$m$ satisfies~\eqref{eq:eikonal} and that~$\mu_A,\mu_B$ are locally finite Radon measures. Then~$J_m$ is countably one-rectifiable and, for every entropy~\eqref{eq:entropy},
\begin{equation}\label{eq:1}
 \muf=[\Phi]\cdot n\,\HH\res J_m\,.
\end{equation}
More precisely,
\begin{equation}\label{eq:36}
 \nu=\frac1{12}\ell^3\,\HH\res J_m,\qquad
 |\muf|\le 3\|a'\|_\infty\,\nu\,.
\end{equation}
\end{mainthm}

Theorem~\ref{thm:A} establishes part~$(\mathrm{d}')$ of the conjecture of De Lellis and Otto~\cite{DLO}. Their hypothesis implies local finiteness of~$\mu_A$ and~$\mu_B$ because~$A$ and~$B$ admit smooth compactly supported entropy extensions. If~$\mu_A$ and~$\mu_B$ are absolutely continuous with respect to area, then~\eqref{eq:36} gives~$\nu=0$ and every entropy production vanishes.

The number of fixed entropies in Theorem~\ref{thm:A} is optimal. For each entropy~$\Phi$ there is a solution of~\eqref{eq:eikonal} with~$\muf=0$ for which at least one of~$\mu_A,\mu_B$ fails to be a locally finite measure. We give the example at the end of Sect.~\ref{sec:proofA}.

Write~$\Delta_hm(x)=m(x+h)-m(x)$. The next theorem answers the regularity question of Ghiraldin and Lamy~\cite{GL}. To record the order in which a line in direction~$e\in\Sone$ crosses a jump, set
\begin{equation}\label{eq:traces}
 (m^e_{\rm in},m^e_{\rm out})=
 \begin{cases}
 (m^-,m^+) &\quad\text{if }e\cdot n>0,\\
 (m^+,m^-) &\quad\text{if }e\cdot n<0\,.
 \end{cases}
\end{equation}
Either order may be used when~$e\cdot n=0$, since the factor~$|e\cdot n|$ vanishes.

\begin{mainthm}[Directional increments]\label{thm:B}
Let~$\psi\in C_c(\Omega\times\Sone\times\Sone)$. Under the assumptions of Theorem~\ref{thm:A},
\begin{equation}\label{eq:51}
 \begin{aligned}
 &\lim_{r\downarrow0}\frac1r\int_{\Omega\cap(\Omega-re)}
      \psi(x,m(x),m(x+re))|\Delta_{re}m(x)|^3\dd x\\
 &\hspace{2cm}=\int_{J_m}\psi(x,m^e_{\rm in},m^e_{\rm out})\,|e\cdot n|\,\ell^3\dd\HH(x)\,
 \end{aligned}
\end{equation}
uniformly in~$e\in\Sone$. In particular, $m\in B^{1/3}_{3,\infty,\loc}(\Omega)$. For every compact~$K\subset\Omega$ and~$0<\delta\le2$,
\begin{equation}\label{eq:56}
 A_K(\delta):=\limsup_{h\to0}\frac1{|h|}\int_K
 \ind_{\{|\Delta_hm|\le\delta\}}|\Delta_hm|^3\dd x
 \le\int_{J_m\cap K\cap\{\ell\le\delta\}}\ell^3\dd\HH\,.
\end{equation}
The constant~$1$ in this bound is optimal.
\end{mainthm}

By~\eqref{eq:36}, the right-hand side of~\eqref{eq:56} tends to zero as~$\delta\downarrow0$. Hence
\begin{equation}\label{eq:2}
 \lim_{\delta\downarrow0}A_K(\delta)=0\,.
\end{equation}
For each fixed~$0<\delta<2$, Proposition~\ref{prop:atom} shows that multiplying the integrand in~\eqref{eq:51} by~$\ind_{\{|\Delta_{re}m|\le\delta\}}$ can destroy convergence. For any prescribed rate of decay, Proposition~\ref{prop:slow} gives a field for which the convergence in~\eqref{eq:2} is slower.

For~$1<p<\infty$, Hashash and Poliakovsky~\cite{HP} proved that the~$p$th power of the jump size of a map in~$B^{1/p}_{p,\infty}(\R^N;\R^k)$ is integrable on its jump set with respect to~$\mathcal H^{N-1}$. For the fields in Theorem~\ref{thm:A} the converse holds locally. Set~$\lambda_p=\ell^p\HH\res J_m$ for~$1\le p<\infty$ and let~$\MM_\loc(\Omega)$ denote the space of locally finite Radon measures.

For~$p>1$ the local Besov condition~$m\in B^{1/p}_{p,\infty,\loc}(\Omega)$ means that~$\|\Delta_hm\|_{L^p(K)}^p=O_K(|h|)$ as~$h\to0$ on each compact~$K\subset\Omega$. At~$p=1$ we use the second differences~$\Delta_hm+\Delta_{-h}m$ in this definition.

\begin{corollary}[Jump sizes and regularity]\label{cor:regularity}
Under the assumptions of Theorem~\ref{thm:A}, for~$1<p<3$ we have
\begin{equation}\label{eq:besov-jump}
 m\in B^{1/p}_{p,\infty,\loc}(\Omega)
 \quad\Longleftrightarrow\quad \lambda_p\in\MM_\loc(\Omega)\,.
\end{equation}
Under either condition, the limit~\eqref{eq:51} holds with~$|\Delta_{re}m|^p$ and~$\ell^p$ in place of~$|\Delta_{re}m|^3$ and~$\ell^3$, uniformly in~$e\in\Sone$. For~$3\le p<\infty$ both conditions and the directional limit hold without any additional assumption. At~$p=1$ we have
\begin{equation}\label{eq:bv-jump}
 m\in B^1_{1,\infty,\loc}(\Omega)
 \quad\Longleftrightarrow\quad m\in BV_\loc(\Omega)
 \quad\Longleftrightarrow\quad \lambda_1\in\MM_\loc(\Omega)\,.
\end{equation}
\end{corollary}

The limit in~\eqref{eq:51} need not hold with first powers. On a disk away from the origin, the vortex~$m(x)=Rx/|x|$ has no jumps, yet~$|\Delta_{re}m|/r\to|\partial_e m|>0$ almost everywhere.

The difficulty in proving Theorem~\ref{thm:A} is that vanishing mean oscillation does not imply convergence of the averages. We first use the determinant identity~\eqref{eq:5} and the cancellation of the translated source terms in~\eqref{eq:8} to obtain the fourth-order estimate~\eqref{eq:9}. Together with a Taylor expansion, it gives local finiteness of all smooth entropy productions. The structure theorem of De Lellis and Otto~\cite{DLO} then gives vanishing mean oscillation at~$\nu$-almost every point outside~$J_m$. Using~\eqref{eq:9} again, we show in Corollary~\ref{lem:localize} that every local weak limit of~$|\Delta_hm|^4\dd x/|h|$ is concentrated on~$J_m$.

Fix a nonnegative radial kernel~$\rho\in C_c^\infty(B_1(0))$ of integral one. Set~$\rho_r(x)=r^{-2}\rho(x/r)$ and~$v_r=m*\rho_r$ on interior subsets of~$\Omega$. The identity~$\Div v_r=0$ improves the estimate for the tangential derivative of the angle of~$v_r$ by one power of the oscillation. The radial component of the difference between the mollified entropy flux and the entropy flux evaluated at~$v_r$ gains one power as well. Pairing the two components with the corresponding derivatives gives the fourth-order remainder in Lemma~\ref{lem:fourth}. The second and third harmonics then determine the limit of~$v_r$ in~$L^1_\loc$ with respect to the diffuse part of~$\nu$. The two complex components of the polar vector in Proposition~\ref{prop:angle} have a common sign factor, so their quotient determines the angle modulo~$2\pi$.

We next compare two families of curves. Ancona, Marconi, and Talamini~\cite{AMT} used the order of scalar states to compare kinetic trajectories on intervals of strict convexity of the flux. For~\eqref{eq:eikonal} the states lie on a circle. We compensate the angular step function by integrating a density supported on two intervals away from the selected direction. The resulting fluxes are periodic and their slopes satisfy~\eqref{eq:17}. We select a set of full measure in each family. Any pair from these sets meeting outside a countable union of Lipschitz graphs satisfies~\eqref{eq:24} at all earlier common times. A nonzero diffuse part would induce opposite angular variations along the two curves. Let~$K$ be the compact set of marked points selected in Sect.~\ref{sec:exclude}. In a neighborhood of~$K$ of width proportional to~$h$, estimate~\eqref{eq:44} bounds by~$o(h)$ the area where the flux correction can affect the velocities. Summing the chord estimates~\eqref{eq:48} then gives the reverse strict inequality~\eqref{eq:50} at a common point.

For Theorem~\ref{thm:B}, we first compute the limit with the polynomial weight in~\eqref{eq:5}. Integration over thin strips transverse to the jump set determines the order of the two traces. Theorem~\ref{thm:A} and the angular cutoff estimate~\eqref{eq:31} give~\eqref{eq:2}, which permits the passage to the cubic weight. For Corollary~\ref{cor:regularity}, bounded angular variation of the kinetic flux gives~\eqref{eq:scale} uniformly in the translation. Integration in the cutoff parameter yields~\eqref{eq:power-tail} for~$1<p<3$.

The paper is organized as follows. In Sect.~\ref{sec:structure}, we use a fourth-order estimate to identify the direction of the possible diffuse part. In Sect.~\ref{sec:proofA}, we prove Theorem~\ref{thm:A} by comparing two families of curves. In Sect.~\ref{sec:proofB}, we prove Theorem~\ref{thm:B} and Corollary~\ref{cor:regularity}, compute the angular variation over small jumps, and give two examples concerning truncation. Appendix~\ref{sec:fourier} gives a second proof of Proposition~\ref{prop:angle} when all~$C^2$ entropy productions are finite measures. Appendix~\ref{sec:pair} gives an alternative proof of the exclusion of the diffuse part.

\medskip
\noindent\textbf{Notation.}
We denote by~$C$ a positive constant which may change from line to line. We write~${B_r=B_r(0)}$ and denote the closed~$s$-neighborhood of~$K$ by~$N_s(K)$. We use Borel representatives throughout. We take convolutions and translations on relatively compact subsets of~$\Omega$, leaving a margin larger than the sum of the radii used. We may first restrict the functions and measures to a slightly larger relatively compact open set and extend them by zero. All differential identities for the extensions are used only in the interior.

\section{Fourth-order estimates and the structure of entropy productions}\label{sec:structure}

We first derive a fourth-order estimate from the two Jin--Kohn productions. It gives local finiteness of all smooth entropy productions and controls the error in the formula for their diffuse parts.

\subsection{The interaction estimate and localization}\label{sec:four}

Lorent and Peng~\cite{LP18} used a different normalization of the fluxes and obtained four times the determinant in~\eqref{eq:5}. Ghiraldin and Lamy~\cite{GL} used this identity to estimate fourth powers of increments of~$m$. In the interaction identity we translate the two source terms back to the same measure before estimating their difference. The resulting bound involves the mean oscillation of~$m$ and localizes fourth powers of increments to the jump set, even when this set is dense.

For the moment we assume only that~$M$ is a locally finite measure. For any two states in~$\Sone$, brackets denote the difference of the corresponding values. Set
\begin{equation}\label{eq:5}
 P(d)=\frac{d^4}{24}-\frac{d^6}{144}\,,\qquad
 \det([A],[B])=P(|[m]|)\ge\frac{|[m]|^4}{72}\,.
\end{equation}
Indeed, increasing both angles by~$\alpha$ acts on the spatial coordinates by a rotation through~$\alpha$. The angular coefficients in the definition of~$A$ and~$B$ rotate the entropy pair through~$2\alpha$. Both rotation matrices have determinant one, so~$\det([A],[B])$ is unchanged. For the states~$e_{\pm\beta}$, with~$0\le\beta\le\pi/2$, put~$s=\sin\beta$. Then~$[A]=(-2s^3/3,0)$ and~$[B]=(0,-s+2s^3/3)$, which proves~\eqref{eq:5}. At a jump in this frame the normal is~$\pm(1,0)$. Hence
\begin{equation}\label{eq:jump-pair}
 |([A]\cdot n,[B]\cdot n)|=\frac{\ell^3}{12}\,.
\end{equation}

For a unit vector~$e$ use coordinates along~$(e,Re)$ and put
\begin{equation*}
 U=(A(m)\cdot e,B(m)\cdot e),\qquad V=(A(m)\cdot Re,B(m)\cdot Re)\,.
\end{equation*}
Thus~$\partial_1U+\partial_2V=M$. Let~$W^t(x)=W(x+te)$, $\Delta W=W^t-W$ and let~$\wedge$ denote the two-dimensional determinant. After spatial mollification of the three quantities the product rule gives
\begin{equation}\label{eq:8}
 \partial_t(\Delta U\wedge\Delta V)=
 M\wedge V^t-M^t\wedge V
 +\partial_1(\Delta U\wedge V^t)+\partial_2(V^t\wedge V)\,.
\end{equation}
In fact, subtracting the first spatial derivative from the left leaves~$\partial_1U\wedge V^t-(\partial_1U)^t\wedge V$. Substitution of~$M-\partial_2V$ gives the formula. The unmollified determinant on the left before differentiation is~$P(|\Delta_{te}m|)$.

\begin{lemma}\label{lem:interact}
Set~$Q_r(x)=r^{-1}\avg_{B_r}|\Delta_hm(x)|^4\dd h$. For each nonnegative~$\eta\in C_c^\infty(\Omega)$,
\begin{equation}\label{eq:9}
 \int\eta Q_r\dd x
 \le C\int\eta(x)\int_0^1\avg_{B_{\lambda r}(x)}
 |m(y)-m(2x-y)|\dd y\dd\lambda\dd\nu(x)+o(1)\,
\end{equation}
as~$r\downarrow0$. In particular,
\begin{equation}\label{eq:37}
 \limsup_{r\downarrow0}\int\eta Q_r\dd x\le C\int\eta\dd\nu\,.
\end{equation}
\end{lemma}

\begin{proof}
Use a spatial mollifier of radius~$\eps$ in~\eqref{eq:8}. For~$k\in B_1\setminus\{0\}$ take~$e=k/|k|$, integrate over~$0<t<r|k|$, divide by~$r$ and average over~$k$. Testing with~$\eta$, the two spatial derivatives cost at most
\begin{equation*}
 C\|\nabla\eta\|_\infty\sup_{|z|\le r}\|\Delta_z m\|_{L^1(U_0)}=o(1)\,
\end{equation*}
uniformly in~$\eps$, where~$U_0\Subset\Omega$ is a fixed enlargement of~$\supp\eta$. Here we used~$V^t\wedge V=\Delta V\wedge V$ and local continuity of translations in~$L^1$. Changing variables in the term with~$M^t$ replaces~$\eta(x)$ by~$\eta(x-te)$, at cost at most~$Ct\|\nabla\eta\|_\infty\nu(U_0)$. The two remaining terms combine into the integral of~$\eta M\wedge(V^t-V^{-t})$ for the mollified fields.

To remove the mollification fix~$r$ and put~$t=\lambda r|k|$. Translating both convolutions back to~$M$, the factors paired with~$dM(x)$ are averages of
\begin{equation*}
 \eta(x+a)V_e(x+a-b\pm\lambda rk)\,,\qquad
 V_e=(A(m)\cdot Re,B(m)\cdot Re)\,,
\end{equation*}
with weights~$\rho_\eps(a)\rho_\eps(b)$. Replacing~$\eta(x+a)$ by~$\eta(x)$ costs~$O_\eta(\eps)$. For each~$\lambda>0$, the change of variables~$y=x\pm\lambda rk$ bounds the remaining integrated error in~$k$ by
\begin{equation*}
 C\min\left\{1,(\lambda r)^{-2}\sup_{|z|\le2\eps}
       \|\Delta_z(A(m),B(m))\|_{L^1(U_0)}\right\}\,.
\end{equation*}
The direction-dependent coefficients have modulus at most one. This bound tends to zero for fixed~$r,\lambda$ and allows dominated convergence against~$d\nu\dd\lambda$. In particular no trace along a prescribed line through a point of~$\supp\nu$ is required. On the left, the mollified determinant converges in local~$L^1$ for each translate and is uniformly bounded. Now use~\eqref{eq:5}, $dt/r=|k|\dd\lambda$ and the Lipschitz bounds for~$A,B$ to obtain~\eqref{eq:9}. The inner average is bounded by two.
\end{proof}

The structure theorem of De Lellis and Otto~\cite{DLO} requires local finiteness of every smooth entropy production. We deduce this property from the estimate for~$Q_r$ by matching the angular coefficient of~$\Phi$ and its first two derivatives at the direction of~$v_r$.

\begin{lemma}\label{lem:frozen}
For every smooth entropy~$\Phi$, $\muf$ is a locally finite Radon measure and
\begin{equation}\label{eq:40}
 |\muf|\le C_\Phi\nu\,.
\end{equation}
\end{lemma}

\begin{proof}
Write~$u(c)=(\cos2c,\sin2c)$ and~$\mathbf a(c)=(\sin(2c)/2,-\cos(2c)/2)$. Define
\begin{equation*}
 b(c)=a'(c)u(c)+\frac{1}{2} a''(c)Ru(c),\qquad
 d(c)=a(c)-b(c)\cdot\mathbf a(c)\,.
\end{equation*}
Since~$\mathbf a'=u$ and~$\mathbf a''=2Ru$, the angular coefficient of~$b(c)\cdot(A,B)+d(c)\operatorname{id}$ agrees with~$a$ through order two at~$c$. For an appropriate constant vector~$C(c)$ it follows that
\begin{equation*}
 \left|\Phi(w)-b(c)\cdot(A(w),B(w))-d(c)w-C(c)\right|
 \le C_\Phi|w-e_c|^4\qquad(w\in\Sone)\,.
\end{equation*}
Let~$e_{c_r(x)}$ be a nearest unit vector to~$v_r(x)$, with a fixed choice at zero. At each~$x$ freeze~$c=c_r(x)$ and integrate the scalar product with~$\nabla\rho_r(x-y)$ at~$w=m(y)$. The constant and linear terms disappear by integration and~\eqref{eq:eikonal}, respectively. Since~$|e_c-m(x)|\le2|v_r(x)-m(x)|$, Jensen's inequality gives
\begin{equation}\label{eq:11}
 \left|\muf*\rho_r-b(c_r)\cdot(M*\rho_r)\right|\le C_\Phi Q_r\,.
\end{equation}
Here~$\muf$ is initially a distribution. Testing and using~\eqref{eq:37} gives~$|\langle\muf,\eta\rangle|\le C_\Phi\int|\eta|\dd\nu$. To use~\eqref{eq:37} with~$|\eta|$, first obtain local mass bounds with smooth cutoffs and then approximate uniformly. This proves~\eqref{eq:40}.
\end{proof}

We apply the structure theorem of De Lellis and Otto~\cite[Theorem~1]{DLO} on an exhaustion of~$\Omega$ by relatively compact open sets. The smooth compactly supported entropies in~\cite{DLO} restrict to smooth entropies in~\eqref{eq:entropy}, as follows by testing on the vortex~$Rx/|x|$ away from the origin. Conversely, a smooth circle entropy extends radially to an annulus and can be cut off away from the circle. The chain rule on smooth unit fields verifies the defining property. Lemma~\ref{lem:frozen} therefore supplies the measure hypothesis.

We obtain a countably rectifiable Borel set~$J$ of~$\sigma$-finite length, with one-sided traces relative to a normal~$n$ to~$J$ at~$\HH$-almost every point. Put~$D=\Omega\setminus J$. Every smooth entropy production agrees with~$[\Phi]\cdot n\,\HH$ on~$J$ and vanishes on each Borel subset of~$D$ of finite length. Applying this assertion to all Borel subsets of such a set gives the same conclusion for the total variation. In particular, by~\eqref{eq:jump-pair},
\begin{equation}\label{eq:6}
 \nu\res J=\frac1{12}\ell^3\,\HH\res J\,.
\end{equation}
Moreover, for~$\HH$-almost every~$x\in D$,
\begin{equation}\label{eq:3}
 \osc_r(x):=\avg_{B_r(x)}|m(y)-(m)_{B_r(x)}|\dd y\longrightarrow0\,.
\end{equation}
This holds at~$\nu$-almost every point of~$D$. It controls oscillations about a mean that may still vary with the radius. A nontrivial approximate jump violates~\eqref{eq:3}, so~$\HH(J_m\setminus J)=0$. On~$J$ the points with distinct traces belong to~$J_m$ up to an~$\HH$-null set. The jump densities vanish where the traces agree. Hence~$\nu\res J=\nu\res J_m$, and the jump formula for~$\muf$ on~$J$ gives its restriction to~$J_m$.

\begin{corollary}\label{lem:localize}
Every local weak limit of~$Q_r\dd x$ as~$r\downarrow0$ is bounded by~$C\nu\res J$. The same holds for~$|\Delta_hm|^4\dd x/|h|$ along arbitrary~$h\to0$. For any compact~$K\subset D$ and any fixed~$0<L<\infty$,
\begin{equation}\label{eq:7}
 \int_{N_{Lr}(K)}Q_r\dd x\longrightarrow0\,.
\end{equation}
\end{corollary}
\begin{proof}
The inner average in~\eqref{eq:9} is bounded by~$2\osc_{\lambda r}(x)$. Apply~\eqref{eq:3} and dominated convergence on~$D$. For~$r=|h|$ average
\begin{equation*}
 |\Delta_hm(x)|^4\le8|\Delta_km(x)|^4+8|\Delta_{k-h}m(x+h)|^4\,
\end{equation*}
over~$k\in B_r$. Since~$B_r-h\subset B_{2r}$, the resulting bound after division by~$r$ is~$8Q_r(x)+64Q_{2r}(x+h)$. A translate of a fixed continuous test converges uniformly to the test. Finally, first cover~$K$ by a fixed cutoff equal to one on a neighborhood, then shrink the neighborhood using~$(\nu\res J)(K)=0$ and outer regularity.
\end{proof}

For any fixed~$\delta>0$, every limit of the cubic increment measures restricted to~$|\Delta_hm|>\delta$ is consequently bounded by~$C\delta^{-1}\nu\res J$. Only small increments can contribute off the jump set.

\subsection{The direction of the diffuse part}\label{sec:polar}

The coefficient~$b$ in~\eqref{eq:11} depends on both~$a'$ and~$a''$. We use~$\Div v_r=0$ to obtain a formula on~$D$ involving only~$a'$. The second and third harmonics then determine the direction of~$v_r$ in the limit.

Extend each entropy to the disk by
\begin{equation}\label{eq:extension}
 \widetilde\Phi(se_c)=\xi(s)\big(\Phi(e_c)+(s-1)a(c)e_c\big)\,,
\end{equation}
where~$\xi$ is smooth, vanishes near zero and equals one on a neighborhood of~$[1/2,1]$. For a finite family~$F=(F_1,\ldots,F_N)$ of smooth entropies let~$a_j$ be their coefficients and~$M_F=(\mu_{F_j})_j$. Put~$E_j=F_j(m)*\rho_r-\widetilde F_j(v_r)$.

\begin{lemma}\label{lem:fourth}
Suppose that~$\Phi$ and a vector~$b$ of smooth periodic functions satisfy
\begin{equation}\label{eq:38}
 a'(c)=\sum_{j=1}^N b_j(c)a_j'(c)\,,
\end{equation}
where~$\Phi$ is smooth. Let~$\widehat b(se_c)=b(c)$ for~$s\ge3/4$, with a smooth radial cutoff to zero for~$s\le1/2$. Then
\begin{equation}\label{eq:39}
 \Div\widetilde\Phi(v_r)=\widehat b(v_r)\cdot(M_F*\rho_r)
 -\Div\left(\sum_j\widehat b_j(v_r)E_j\right)+R_r,\qquad
 |R_r|\le C_{\Phi,F,b,\rho}Q_r\,.
\end{equation}
Each~$E_j$ tends to zero in~$L^1_\loc$.
\end{lemma}
\begin{proof}
At points where~$v_r=se_c$ with~$s\ge3/4$, write~$e=e_c$ and~$\tau=Re$. In a local angular chart,
\begin{equation}\label{eq:radial}
 e\cdot\nabla s+s\tau\cdot\nabla c=0\,,\qquad
 \Div\widetilde\Phi(v_r)=(s-1)a'(c)e\cdot\nabla c\,.
\end{equation}
The first equality is~$\Div v_r=0$. The second follows by differentiating~\eqref{eq:extension} and using the first. In view of~\eqref{eq:38}, the only remainder in~\eqref{eq:39} on this region is~$\sum_j b'_j(c)\nabla c\cdot E_j$.

Set~$D_k=\avg_{B_r(x)}|m(y)-v_r(x)|^k\dd y$. Differentiating the weighted variance
\begin{equation*}
 1-s^2=\int\rho_r(x-y)|m(y)-v_r(x)|^2\dd y\,
\end{equation*}
gives~$|\nabla s|\le CD_2/r$, since the first central moment vanishes. Using the zero integral of the kernel gradient and then~\eqref{eq:radial} yields
\begin{equation*}
 |\nabla c|\le \frac{CD_1}{r}\,,\qquad |\tau\cdot\nabla c|\le\frac{CD_2}{r}\,.
\end{equation*}
On the other hand, $E_j$ is the weighted average of~$F_j(m(y))-F_j(e)-a_j(c)(m(y)-e)$. At~$m(y)=e_{c+\alpha}$ with~$|\alpha|\le\pi$ this difference is
\begin{equation*}
 \int_0^\alpha\big(a_j(c+u)-a_j(c)\big)Re_{c+u}\dd u\,.
\end{equation*}
The component along~$e$ gains a power of~$|\alpha|$ since~$e\cdot Re_{c+u}=-\sin u$. Using
\begin{equation*}
 |\alpha|\le\frac{\pi}{2}|m(y)-e|\le\pi|m(y)-v_r(x)|\,,
\end{equation*}
we obtain~$|E_j|\le CD_2$ and~$|e\cdot E_j|\le CD_3$. Pairing the two components separately gives
\begin{equation*}
 |\nabla c\cdot E_j|\le \frac{C(D_1D_3+D_2^2)}{r}\le\frac{CD_4}{r}\le C'Q_r\,.
\end{equation*}
The last bound follows by inserting~$m(x)$ and applying Jensen's inequality to~$v_r(x)-m(x)$.

If~$s<3/4$, then~$D_4\ge4^{-4}$. Every term defining the remainder is~$O(r^{-1})$, since~$M_F*\rho_r$ is the divergence of the mollified bounded fluxes. The same bound by~$C Q_r$ follows. Local~$L^1$ convergence of~$E_j$ follows from approximation by convolution and continuity of the extensions.
\end{proof}

\begin{proposition}\label{prop:angle}
There exist a Borel angle~$\theta_*:D\to\T$ and a locally finite signed Radon measure~$q_0$ on~$\Omega$ carried by~$D$ such that for every~$C^2$ entropy
\begin{equation}\label{eq:10}
 |q_0|=\nu\res D,\qquad \muf\res D=a'(\theta_*)q_0,\qquad
 v_r\longrightarrow e_{\theta_*}\quad\text{in }L^1_\loc(\nu\res D)\,.
\end{equation}
\end{proposition}
\begin{proof}
First take~$\Phi$ smooth. Use~$F_1=A,F_2=B$ and choose~$F_3,F_4$ with angular coefficients~$\sin(3c)/3$ and~$-\cos(3c)/3$. Orthogonality to the first harmonics guarantees periodic primitives. Write
\begin{equation*}
 U(c)=(\cos2c,\sin2c,\cos3c,\sin3c),\qquad
 \mathsf P(c)=\frac{1}{2} U(c)\otimes U(c),\qquad M_F=p\Lambda\,,
\end{equation*}
where~$\Lambda=|M_F|$. By Lemma~\ref{lem:frozen}, $\nu\le\Lambda\le C\nu$. The matrix~$\mathsf P$ is an orthogonal projection. Take~$b_\Phi=a'U/2$ in~\eqref{eq:38} and set~$f_\Phi=d\muf/d\Lambda$.

\emph{Testing on~$D$.}
We claim that on each~$V\Subset\Omega$,
\begin{equation}\label{eq:41}
 b_\Phi(c_r)\cdot p\rightharpoonup^* f_\Phi
 \quad\text{in }L^\infty(\Lambda\res(D\cap V))\,.
\end{equation}
For~$\eta\in C_c^\infty(\Omega)$, move the convolution in the first term of~\eqref{eq:39} onto~$\eta\,\widehat b_\Phi(v_r)$. At~$\Lambda$-almost every~$y\in D$,~\eqref{eq:3} gives
\begin{align*}
 \sup_{|x-y|\le r}|v_r(x)-(m)_{B_{2r}(y)}|
     &\le 4\pi\|\rho\|_\infty\osc_{2r}(y)\,,\\
 1-|(m)_{B_{2r}(y)}|&\le\osc_{2r}(y)\,.
\end{align*}
Thus on this ball~$\eta(x)\widehat b_\Phi(v_r(x))$ differs uniformly from~$\eta(y)b_\Phi(c_r(y))$ by~$o(1)$ for each such~$y$. The part on~$J$ is bounded using the sup norm of~$\widehat b_\Phi$ and the uniform convergence of the mollifications of~$|\eta|$. The divergence error tends to zero in distributions. Corollary~\ref{lem:localize} controls the remaining error, giving
\begin{equation*}
 \limsup_{r\downarrow0}\left|\int_D\eta\,(b_\Phi(c_r)\cdot p-f_\Phi)\dd\Lambda\right|
 \le C_\Phi\int_J|\eta|\dd\Lambda\,.
\end{equation*}
Extend any~$L^1(\Lambda\res(D\cap V))$ test by zero to~$J$ and outside~$V$. Approximate this extension in~$L^1(\Lambda)$ by smooth tests in a slightly larger interior set. The left-hand densities are uniformly bounded and the right side tends to zero in the approximation. This proves~\eqref{eq:41} even for dense~$J$.

\emph{Recovery of the direction.}
For~$\Phi=F_i$, the four relations~\eqref{eq:41} give~$\mathsf P(c_r)p\rightharpoonup^*p$. Testing against~$p$ on~$D\cap V$ yields
\begin{equation}\label{eq:42}
 \int_{D\cap V}|p-\mathsf P(c_r)p|^2\dd\Lambda
 =\int_{D\cap V}(1-p\cdot\mathsf P(c_r)p)\dd\Lambda\longrightarrow0\,.
\end{equation}
Along an almost everywhere convergent subsequence of the errors, every cluster angle~$c$ satisfies~$p=\pm U(c)/\sqrt2$. The two complex components have a common sign, so
\begin{equation*}
 e^{ic}=\frac{p_3+ip_4}{p_1+ip_2}\,.
\end{equation*}
This formula defines a unique Borel direction~$e_{\theta_*}$ up to a null set, consistently on a countable exhaustion. Since every sequence of radii has a further subsequence with this limit, the whole family converges in local~$L^1(\Lambda\res D)$. The mean oscillation estimate permits replacing~$e_{c_r}$ by~$v_r$.

Return to~\eqref{eq:41} with this direction. It gives~\eqref{eq:10} for smooth entropies with
\begin{equation*}
 q_0=\frac{1}{2}(U(\theta_*)\cdot p)\Lambda\res D\,.
\end{equation*}
Indeed, $|q_0|=\Lambda\res D/\sqrt2=\nu\res D$ because~$|(p_1,p_2)|=1/\sqrt2$ at~$\Lambda$-almost every point of~$D$.

\emph{Extension to twice differentiable entropies.}
For a jump of half-angle~$\beta\in(0,\pi/2]$, the normal is parallel to the midpoint direction of a short arc. In coordinates centered on this direction, integration by parts against~$\sin u$ gives
\begin{equation}\label{eq:jumpbound}
 |[\Phi]\cdot n|
 \le 2\|a'\|_\infty(\sin\beta-\beta\cos\beta)
 \le 2\|a'\|_\infty\sin^3\beta
 =\frac{1}{4}\|a'\|_\infty\ell^3\,.
\end{equation}
The second inequality uses~$\sin\beta\cos\beta\le\beta$. Together with~\eqref{eq:6} and the formula on~$D$, this gives~$|\muf|\le3\|a'\|_\infty\nu$. Periodic mollification of~$a\in C^1$ preserves the vanishing first harmonics. The corresponding normalized primitives converge in~$C^2$ and their productions are Cauchy in local total variation. Their distributional limit is~$\muf$. This proves the assertion.
\end{proof}

\section{Proof of Theorem~\ref{thm:A}}\label{sec:proofA}

Proposition~\ref{prop:angle} reduces the concentration problem to showing that~$q_0=0$. If~$q_0$ were nonzero, the angular variations of two curves would force them to violate the order in~\eqref{eq:24}.

\subsection{Two ordered families of curves}\label{sec:flows}

We construct two families of curves with opposite angular variations over the same points of~$D$. The step function~$\ind_{\{z>s\}}$ has different values at the endpoints of~$(-\pi,\pi]$. To obtain periodic fluxes we distribute the compensating term over two intervals away from~$s$. We choose the weights on these intervals so that the two families satisfy opposite velocity inequalities with the same bound.

Fix a positively oriented orthonormal frame. In these coordinates write~$x=(t,y)$ and set~$v(z)=(\cos z,\sin z)$. Write~$m=Rv(z)$ with~$-\pi<z\le\pi$. Define~$\lambda$ by
\begin{equation*}
 \frac{d}{dz}\Phi(Rv(z))=\lambda(z)v(z)\,.
\end{equation*}
In the original frame~$\lambda(z)=-a(z+\pi/2)$. In a rotated frame the argument is shifted by the rotation angle as well. Let~$z_*$ be the angle representing~$e_{\theta_*}=Rv(z_*)$ in the chosen frame and set~$q=-q_0$. By~\eqref{eq:10}, $\muf\res D=\lambda'(z_*)q$.

At a jump choose a short arc~$z^\pm=\gamma\pm\epsilon\beta$ with~$0<\beta\le\pi/2$, $\epsilon=\pm1$. Then~$[m]=-2\epsilon\sin\beta\,v(\gamma)$, so~$n=\kappa Rv(\gamma)$ for~$\kappa=\pm1$. All choices can be made Borel, using either semicircle for antipodal states. Direct integration gives
\begin{align*}
 [\Phi]\cdot n
 &=\epsilon\kappa\int_{-\beta}^{\beta}\lambda(\gamma+u)\sin u\dd u\\
 &=\epsilon\kappa\int_{-\beta}^{\beta}\lambda'(\gamma+u)(\cos u-\cos\beta)\dd u\,.
\end{align*}
Define a signed measure on~$\Omega\times\T$ by
\begin{equation}\label{eq:14}
 \begin{aligned}
 \cQ(dx,dz)&=q(dx)\delta_{z_*(x)}(dz)+(\HH\res J)(dx)\,W_x(z)\dd z\,,\\
 W_x(z)&=\epsilon\kappa\,(\cos(z-\gamma)-\cos\beta)_+\,.
 \end{aligned}
\end{equation}
Set~$W_x=0$ at equal traces. Its angular mass is~$\|W_x\|_1=2(\sin\beta-\beta\cos\beta)\le\ell^3/4$, so~$\cQ$ is locally finite by~\eqref{eq:6}. For each~$C^2$ entropy,
\begin{equation}\label{eq:15}
 \muf(dx)=\int_\T\lambda'(z)\,\cQ(dx,dz)\,.
\end{equation}
Changing the chosen semicircle at an antipodal jump changes~$W_x$ by a first harmonic. Its pairing with~$\lambda'$ vanishes by periodic integration by parts and~$\int_\T\lambda(z)v(z)\dd z=0$.

Fix~$0<a_0<b<c<\pi/2$ and put~$I=(-a_0,a_0)$. Take a nonnegative function~$f_+\in C_c^\infty((b,c))$ and normalize it so that~$\int v(u)f_+(u)\dd u=(1,L)$. Then~$\tan b<L<\tan c$. Let~$f_-(u)=f_+(-u)$ and set
\begin{equation*}
 d_\pm(s)=\frac{1}{2}\left(\cos s\pm\frac{\sin s}{L}\right),\qquad
 F(s,u)=d_+(s)f_+(u)+d_-(s)f_-(u)\,.
\end{equation*}
For~$s\in I$ both weights are positive and~$\int v(u)F(s,u)\dd u=v(s)$. Define
\begin{equation}\label{eq:16}
 H(s,z)=v(s)\ind_{\{z>s\}}-\int_0^z v(u)F(s,u)\dd u,\qquad
 E(s,z)=v(s)-H(s,z)\,.
\end{equation}
The two endpoint values of~$H$ at~$\pm\pi$ coincide with~$d_-(s)(1,-L)$, so both fluxes are periodic in~$z$.

\begin{lemma}\label{lem:order}
Write~$V=\tan c$ and~$B_0(z)=\tan(\max\{-a_0,\min\{z,a_0\}\})$ for the chosen representative of~$z$. Each~$P\in\{H,E\}$ satisfies~$0\le P_1\le1$ and~$|P_2|\le VP_1$. Moreover,
\begin{equation}\label{eq:17}
 H_2(s,z)\le B_0(z)H_1(s,z),\qquad E_2(s,z)\ge B_0(z)E_1(s,z)\,.
\end{equation}
Whenever~$|z|<b$ and~$P_1>0$, the slope~$P_2/P_1$ equals~$\tan s$.
\end{lemma}
\begin{proof}
If~$|z|<b$, the fluxes are~$v(s)\ind_{\{z>s\}}$ and~$v(s)\ind_{\{z\le s\}}$. For~$z\ge b$, the flux~$E$ is the part of the positive interval already integrated, with slope at least~$\tan b$ when nonzero. The residual~$H$ is the rest of that interval together with the entire negative interval. Its slope is at most that of the sum~$v(s)$. For~$z\le-b$, $H$ is the integral over~$[z,0]$ with slope at most~$-\tan b$ when nonzero. The remainder~$E$ has slope at least~$\tan s$. These comparisons use positive weights in the first coordinate. All the contributing vectors have slope between~$-V$ and~$V$, and the first coordinates sum to~$\cos s$.
\end{proof}

For~$\varphi\in C_c^\infty(I)$ the integrated flux~$\int_I\varphi(s)H(s,z)\dd s$ is a smooth entropy. Its angular coefficient is~$\lambda(z)=\varphi(z)-\int_I\varphi(s)F(s,z)\dd s$, with~$\varphi$ extended by zero. Applying~\eqref{eq:15} to this coefficient gives, on~$\Omega\times I$,
\begin{equation}\label{eq:18}
 \begin{aligned}
 \Div_x H(s,z(x))&=-\partial_s\cQ+\cR\,,\\
 \cR(dx,ds)&=-ds\int_\T\partial_zF(s,z)\,\cQ(dx,dz)\,.
 \end{aligned}
\end{equation}
The identity holds first for tensor products and then, by density, for all smooth compactly supported tests. Since~$E+H=v(s)$, we have~$\Div_x E=-\Div_x H$. The measure~$\cR$ is locally finite. Differentiating~$W_x$ in~$z$ would give~$\|\partial_z W_x\|_1=2(1-\cos\beta)$, which is of order~$\ell^2$. To retain the cubic bound on the angular mass, we use~$\cQ$ as the last component of a current.

Let~$0\le\zeta\le1$ be smooth with compact support in~$\Omega\times I$. Set~$\epsilon_H=1$, $\epsilon_E=-1$. For~$P=H,E$ define the vector measure
\begin{equation}\label{eq:19}
 T_P=\big(\zeta P_1\dd x\dd s,\ \zeta P_2\dd x\dd s,\ \epsilon_P\zeta\cQ\big)\,
\end{equation}
on~$\R^3$, extending by zero. We view it as a one-dimensional current. By~\eqref{eq:18},
\begin{equation*}
 \Div_{x,s}T_P=\epsilon_P\zeta\cR+
 (P\cdot\nabla_x\zeta)\dd x\dd s+\epsilon_P(\partial_s\zeta)\cQ\,.
\end{equation*}
Thus both the current and its boundary have finite mass.

\begin{lemma}\label{lem:curves}
For each~$P$ there is a finite positive measure~$\omega_P$ on injective constant-speed Lipschitz paths~$\gamma=(T,Y,S):[0,1]\to\R^3$ such that
\begin{equation}\label{eq:20}
 T_P=\int\gamma\pp(\dot\gamma\dd\tau)\dd\omega_P,\qquad
 |T_P|=\int\gamma\pp(|\dot\gamma|\dd\tau)\dd\omega_P\,.
\end{equation}
Here~$\gamma\pp$ denotes pushforward. The same mass identity holds for the positive and negative parts of each component separately.
\end{lemma}
\begin{proof}
A subcurrent~$C$ with~$|C|+|T_P-C|=|T_P|$ has the same polar direction as~$T_P$ on its mass. Its first component is nonnegative. If~$\Div C=0$, testing with a function equal to~$t$ near the compact support forces the first component to vanish. The bound~$|P_2|\le VP_1$ forces the second to vanish too. The remaining compactly supported measure has zero derivative in~$s$ and is therefore zero. This proves acyclicity.

We apply Smirnov's decomposition theorem for acyclic normal currents of dimension one~\cite[Theorem~C]{Sm} in the formulation of Paolini and Stepanov~\cite{PS}. It gives simple oriented arcs and equality of the total mass with the integral of their lengths. The length measure on the right of~\eqref{eq:20} dominates~$|T_P|$ and has the same total mass, so the measures agree. The measure of arcs is finite by the endpoint identity. Almost every arc stays in~$\supp\zeta$ by continuity and constant positive speed.

The parametrization with constant speed is a Borel choice. In~$C([0,1];\R^3)$, injectivity is expressed by positive minimum separation on each compact set of parameter pairs with distance at least~$1/k$. Length on rational subintervals is Borel by polygonal approximation. Finite total length and proportionality of length to parameter duration on these subintervals give the Borel set of constant-speed simple arcs. Use on the oriented curve classes the distance obtained by taking the infimum of the uniform distance over increasing reparametrizations of one path, identifying classes at distance zero as in~\cite{PS}. The quotient map is continuous, so the quotient is separable. On simple arcs distance zero preserves the image and the orientation, and parametrization by normalized arc length is unique. The quotient map is thus injective on the Borel set of constant-speed simple arcs. Applying the Lusin--Souslin theorem~\cite{Kec} in the completion of the quotient gives a Borel inverse on the image.

Let~$\xi=dT_P/d|T_P|$, extended by zero on its exceptional set. Subtracting the pairing with~$\xi$ from the mass identity gives
\begin{equation*}
 \iint\big(|\dot\gamma|-\xi(\gamma)\cdot\dot\gamma\big)\dd\tau\dd\omega_P=0\,.
\end{equation*}
The integrand is nonnegative. Consequently~$\dot\gamma=|\dot\gamma|\xi(\gamma)$ almost everywhere. Applying this identity to the positive and negative parts of each coordinate proves the last assertion.
\end{proof}

In particular, the last component in Lemma~\ref{lem:curves} satisfies
\begin{equation}\label{eq:vertical}
 \int\gamma\pp(|\dot S|\dd\tau)\dd\omega_P=\zeta|\cQ|,\qquad
 \int\gamma\pp(\dot S\dd\tau)\dd\omega_P=\epsilon_P\zeta\cQ\,.
\end{equation}
Also~$\dot T\ge0$ and~$|\dot Y|\le V\dot T$. Thus~$Y=y_\gamma(T)$ for a~$V$-Lipschitz function on~$[T(0),T(1)]$. Write~$I_\gamma=(T(0),T(1))$ and define~$s_\gamma(t)$ by evaluating~$S$ at the leftmost parameter over~$t$. Purely vertical arcs have empty~$I_\gamma$. Only countably many levels have more than one preimage. This choice is Borel since the inverse can be written as~$\inf\{\tau:T(\tau)\ge t\}$. Derivatives may be taken as Borel limits of difference quotients wherever these exist.

The change of variables~$T\pp(\dot T\dd\tau)=\LL^1\res I_\gamma$ in the first component gives, for nonnegative Borel~$g$,
\begin{equation}\label{eq:21}
 \int\!\int_{I_\gamma}g(t,y_\gamma(t),s_\gamma(t))\dd t\dd\omega_P
 =\int g(t,y,s)\zeta(t,y,s)P_1(s,z(t,y))\dd t\dd y\dd s\,.
\end{equation}
Since~$\zeta P_1\le1$, the time spent in a planar set, integrated against~$\omega_P$, is bounded by~$|I|$ times its area. Let~$r_P(t,y,s)$ be the ratio~$P_2/P_1$ at~$(s,z(t,y))$ when~$P_1>0$, and zero otherwise. By Lemma~\ref{lem:order} the components of~$T_P$ satisfy~$T_{P,2}=r_PT_{P,1}$. Hence~$\xi_2=r_P\xi_1$ for~$|T_P|$-almost every point, where~$\xi=dT_P/d|T_P|$. By~\eqref{eq:20} this relation holds along~$\omega_P$-almost every curve for~$|\dot\gamma|\dd\tau$-almost every~$\tau$. The polar identity and the chain rule for~$Y=y_\gamma(T)$ give
\begin{equation*}
 r_P(\gamma(\tau))\dot T(\tau)=\dot Y(\tau)=y_\gamma'(T(\tau))\dot T(\tau)
 \quad\text{for }\dot T\dd\tau\text{-almost every }\tau\,.
\end{equation*}
Changing variables by~$T$, we obtain~$y_\gamma'(t)=r_P(t,y_\gamma(t),s_\gamma(t))$ for almost every~$t\in I_\gamma$. By~\eqref{eq:21} the set where~$P_1=0$ has zero occupation measure.

We will measure angular changes with
\begin{equation}\label{eq:22}
 L_\gamma=T\pp(|\dot S|\dd\tau),\qquad N_\gamma=T\pp(\dot S\dd\tau)\,.
\end{equation}
The measure~$L_\gamma$ counts the variation of~$S$ even on vertical segments, where~$T$ is constant. To include these contributions, we differentiate~$S$ with respect to the original parameter~$\tau$.

\subsection{Exclusion of diffuse production}\label{sec:exclude}

Suppose that~$|q|(D)>0$. Choose a frame so that~$|z_*|<a_0/2$ on a set of positive~$|q|$-measure, using finitely many rotations to cover the circle. Restrict to a part of fixed sign. We may assume that~$dq/d|q|=-1$ there. Indeed, replacing~$m(x)$ by~$m(-x)$ on~$-\Omega$ preserves the values of the field and reverses the signs of all pushed-forward productions. The direction in Proposition~\ref{prop:angle} is unchanged under this pullback since the kernel is radial.

By~\eqref{eq:10}, a subsequence, Egorov's theorem and inner regularity on a relatively compact subdomain give a compact set~$K\subset D$ in this part and radii~$h_i\downarrow0$ with
\begin{equation}\label{eq:43}
 M_0=|q|(K)>0,\qquad
 \sup_{x\in K}|v_{h_i}(x)-Rv(z_*(x))|\longrightarrow0\,.
\end{equation}
For limits in this subsection we take~$h=h_i$. Put~$Z=\{x:|z(x)|\ge b\}$. For every fixed~$C_0>0$,
\begin{equation}\label{eq:44}
 |Z\cap N_{C_0 h}(K)|=o(h)\,.
\end{equation}
Indeed, for~$x$ in this intersection, choose~$x_0\in K$ within~$C_0h$. The angular separation in~\eqref{eq:43} gives~$|m(x)-v_h(x_0)|\ge\sin((b-a_0/2)/2)$ for small~$h$. By Jensen's inequality and the kernel bound,
\begin{equation*}
 |m(x)-v_h(x_0)|^4
 \le C(C_0,\rho)\,hQ_{(C_0+1)h}(x)\,.
\end{equation*}
Integrating over the neighborhood and applying~\eqref{eq:7} proves~\eqref{eq:44}.

Choose the cutoff~$\zeta$ in~\eqref{eq:19} equal to one near~$K\times[-a_0/2,a_0/2]$. On the product of paths and their original parameters, set
\begin{equation}\label{eq:45}
 \pi(\gamma,\tau)=(T(\tau),Y(\tau)),\qquad
 d\mathfrak m_P=\ind_K(\pi(\gamma,\tau))|\dot S(\tau)|\dd\tau\dd\omega_P(\gamma)\,.
\end{equation}
Call such a path with a distinguished parameter a marked path. By~\eqref{eq:14} and~\eqref{eq:vertical}, $\pi\pp\mathfrak m_P=|q|\res K$ for both families. At~$\mathfrak m_P$-almost every mark, writing~$(t,y)=\pi(\gamma,\tau)$, we have
\begin{equation}\label{eq:46}
 0<\tau<1,\qquad S(\tau)=z_*(t,y),\qquad \epsilon_P\dot S(\tau)<0\,.
\end{equation}
The sign uses the componentwise absence of cancellation. Points with~$\dot S=0$ have no marked mass.

At these marks~$T^{-1}(\{t\})=\{\tau\}$. To see this, use~\eqref{eq:vertical} on the complement of the graph~$s=z_*(x)$ over~$K$. For almost every curve the angular variation over~$K$ gives that complement zero mass. On any interval where~$T$ is constant, $Y$ is constant too. If its base point belongs to~$K$, the variation of~$S$ on this interval must be carried by a single level of~$S$. An absolutely continuous real function has derivative zero almost everywhere on each of its level sets. Hence~$S$ is constant on the interval, contrary to injectivity unless it is a singleton. Thus~$t\in I_\gamma$ and~$L_\gamma(\{t\})=0$ at the marks under consideration.

On intervals of strict convexity of the scalar flux, Ancona, Marconi, and Talamini~\cite{AMT} used the order of the states to compare the velocities of kinetic trajectories. Here the common bound in~\eqref{eq:17} plays this role. We compare curves whose marked points have the same projection. Since the distribution of such pairs may be singular with respect to~$\omega_H\otimes\omega_E$, we need to choose a set of full measure in each family separately.

\begin{lemma}\label{lem:nocross}
There are sets of full~$\omega_H$- and~$\omega_E$-measure and a countable union~$\mathcal G$ of Lipschitz graphs of finite length with the following property. Let~$I_H$ and~$I_E$ denote the lifetimes~$I_\gamma$ of two curves from these respective sets. If the curves meet at~$(t,y)\notin\mathcal G$ with~$t\in I_H\cap I_E$, then
\begin{equation}\label{eq:24}
 y_H(u)\ge y_E(u)\qquad
 \text{for every }u<t\text{ in }I_H\cap I_E\,.
\end{equation}
In particular, $|q|(K\cap\mathcal G)=0$.
\end{lemma}

\begin{proof}
Put~$\mathfrak b(t,y)=B_0(z(t,y))$, extended by zero outside~$\Omega$. By~\eqref{eq:17} and~\eqref{eq:21}, almost every~$H$ curve satisfies~$y_H'\le\mathfrak b(u,y_H(u))$ for almost every interior time~$u$. At almost every such time~$y_H(u)$ is a Lebesgue point of~$\mathfrak b(u,\cdot)$ with the chosen representative value. This follows by Fubini and the bounded occupation density in~\eqref{eq:21}. For the~$E$ curves the velocity inequality is reversed.

Fix such an~$H$ curve and a closed interval~$[r,R_1]\subset I_H$ with rational endpoints. Consider the~$E$ curves with~$[r,R_1]\subset I_E$. If~$d=y_E-y_H$ passes from a positive to a negative value, absolute continuity of~$\min\{\delta,\max\{d,0\}\}$ gives
\begin{equation*}
 \liminf_{\delta\downarrow0}\frac1\delta
 \int_r^{R_1}\ind_{\{0<d<\delta\}}(-d')_+\dd u\ge1\,.
\end{equation*}
By the velocity inequalities, $(-d')_+\le|\mathfrak b(u,y_E(u))-\mathfrak b(u,y_H(u))|$ almost everywhere. Using~\eqref{eq:21}, the integral over the~$E$ family before taking the lower limit is bounded by
\begin{equation*}
 |I|\int_r^{R_1}\frac1\delta\int_{y_H(u)}^{y_H(u)+\delta}
 |\mathfrak b(u,w)-\mathfrak b(u,y_H(u))|\dd w\dd u=o(1)\,.
\end{equation*}
Indeed the inner average tends to zero and is bounded by~$2\|\mathfrak b\|_\infty$. Fatou's lemma excludes strict crossing for this fixed~$H$ curve and almost every~$E$ curve.

View the~$E$ measure on the closed subspace of continuous paths where~$T$ is nondecreasing and~$|Y(\tau)-Y(\sigma)|\le V|T(\tau)-T(\sigma)|$ for all parameters. This is a separable metric space, so the support has full measure. Evaluation of~$y_\gamma(u)$ is continuous on the open set~$T(0)<u<T(1)$. Indeed, for~$T(\tau)=u$ and~$\gamma_j\to\gamma$ uniformly,
\begin{equation*}
 |y_{\gamma_j}(u)-Y(\tau)|\le V|u-T_j(\tau)|+|Y_j(\tau)-Y(\tau)|\,.
\end{equation*}
For each fixed~$H$ curve satisfying the preceding conditions, strict crossing at two specified interior times is therefore an open event in the space of~$E$ curves. The event has measure zero, since we can cover it by taking the countable union over intervals with rational endpoints contained in both lifetimes and containing the two times in their interior. Thus the support of~$\omega_E$ excludes strict crossing for every such~$H$ curve.

For rational~$r<R_1$ and~$d_0\in\mathbb Q$, take the pointwise supremum on~$[r,R_1]$ of all such~$y_H$ with~$[r,R_1]\subset I_H$ and~$y_H(r)<d_0$. Omit empty families. Each supremum is a finite~$V$-Lipschitz function. Every curve in the support of~$\omega_E$ with~$[r,R_1]\subset I_E$ and~$y_E(r)>d_0$ lies on or above its graph. If~$y_H(u)<y_E(u)$ at some common interior time~$u<t$ before a meeting at time~$t$, choose a rational time~$r<t$ near~$u$ and a rational~$d_0$ with~$y_H(r)<d_0<y_E(r)$. Choose~$R_1>t$ so that~$[r,R_1]\subset I_H\cap I_E$. Their meeting point lies on that graph. Taking the countable union proves~\eqref{eq:24}. The last assertion follows from~$|q|=\nu\res D$ and the fact that~$\nu$ vanishes on every subset of~$D$ of finite length~\cite{DLO}.
\end{proof}

In~\eqref{eq:48} we bound the signed chord difference from below by~$h/4$ times the angular variation on~$(t-h/2,t)$, up to an error from~$Z$. We allow~$L_\gamma$ to have a singular part in time.

\begin{lemma}\label{lem:chords}
At~$\mathfrak m_P$-almost every mark, for all sufficiently small~$h>0$,
\begin{equation}\label{eq:48}
 \begin{aligned}
 C_P(\gamma,\tau,h)&:=\epsilon_P\big[y_\gamma(t)-y_\gamma(t-h)-h\tan S(\tau)\big]\\
 &\ge\frac h4L_\gamma((t-h/2,t))-2V\int_{t-h}^t\ind_Z(u,y_\gamma(u))\dd u\,.
 \end{aligned}
\end{equation}
Along the sequence in~\eqref{eq:43}, both families satisfy
\begin{equation}\label{eq:49}
 \mathfrak m_P\{[t-h,t]\subset I_\gamma,\ C_P(\gamma,\tau,h)>0\}\longrightarrow M_0\,.
\end{equation}
\end{lemma}

\begin{proof}
Almost every mark in~\eqref{eq:45} is a differentiability point of~$S$ and a Lebesgue point of~$|\dot S|$ in the original parameter. By~\eqref{eq:46}, for all~$\sigma<\tau$ sufficiently close to~$\tau$,
\begin{equation}\label{eq:47}
 \epsilon_P(S(\sigma)-S(\tau))
 \ge\frac12\int_\sigma^\tau|\dot S(\xi)|\dd\xi\,.
\end{equation}
Indeed, after division by~$\tau-\sigma$ both expressions, with the factor~$1/2$ removed from the second, tend to~$|\dot S(\tau)|$, which is positive. As~$u\uparrow t$, all preimages of~$u$ tend to~$\tau$ by compactness and uniqueness of the preimage of~$t$. For~$T(\sigma)=u$ we have~$T^{-1}((u,t))\subset(\sigma,\tau)$. Thus
\begin{equation*}
 \epsilon_P(s_\gamma(u)-S(\tau))\ge\frac{1}{2} L_\gamma((u,t))\,.
\end{equation*}
The derivative of the tangent is at least one on~$I$. For almost every~$u\in I_\gamma$, Lemma~\ref{lem:order} and~\eqref{eq:21} give
\begin{equation*}
 |y_\gamma'(u)-\tan s_\gamma(u)|\le2V\ind_Z(u,y_\gamma(u))\,.
\end{equation*}
Integrating over~$[t-h,t]$, retain the positive lower bound on the first half and use nonnegativity of the signed tangent difference on the second. This gives~\eqref{eq:48} for either sign.

The marks for which the lifetime condition or~\eqref{eq:48} fails have mass tending to zero, by dominated convergence. For the remaining marks where~$C_P\le0$,
\begin{equation}\label{eq:28}
 L_\gamma((t-h/2,t))\le\frac{8V}{h}\int_{t-h}^t\ind_Z(u,y_\gamma(u))\dd u\,.
\end{equation}
For~$\omega_P$-almost every~$\gamma$, let~$\mathcal B_h(\gamma)$ consist of the parameters~$\tau$ of these marks with~$L_\gamma(\{T(\tau)\})=0$. By the argument following~\eqref{eq:46}, this restriction discards no marked mass. Set
\begin{equation*}
 \mu_{\gamma,h}=T\pp\big(\ind_{\mathcal B_h(\gamma)}|\dot S|\dd\tau\big)
 \le L_\gamma,\qquad Z_h=Z\cap N_{\sqrt{1+V^2}\,h}(K)\,.
\end{equation*}
Partition time into cells~$[a,a+h/2)$. If~$t=T(\tau)$ lies in this cell for~$\tau\in\mathcal B_h(\gamma)$, then~$t-h/2<a$. Since~$(t,y_\gamma(t))\in K$ and~$y_\gamma$ is~$V$-Lipschitz, the graph over~$[t-h,t]$ lies in~$N_{\sqrt{1+V^2}\,h}(K)$. By~$L_\gamma(\{t\})=0$ and~\eqref{eq:28},
\begin{equation*}
 \mu_{\gamma,h}([a,t])\le L_\gamma((t-h/2,t))
 \le\frac{8V}{h}\int_{[a-h,a+h/2]\cap I_\gamma}\ind_{Z_h}(u,y_\gamma(u))\dd u\,.
\end{equation*}
This bound is independent of~$t$. In each cell containing selected times, use their maximum if it exists and otherwise take a sequence of selected times increasing to their supremum. In the latter case the intervals~$[a,t]$ cover all selected times in the cell, so continuity from below gives the same bound for~$\mu_{\gamma,h}([a,a+h/2))$. The enlarged cells overlap at most four times. Summing and integrating against~$\omega_P$, we obtain from~\eqref{eq:21} and~\eqref{eq:44}
\begin{equation*}
 \int\mu_{\gamma,h}(\R)\dd\omega_P
 \le\frac{32V|I|}{h}\big|Z\cap N_{\sqrt{1+V^2}\,h}(K)\big|=o(1)\,.
\end{equation*}
This proves~\eqref{eq:49}. The estimate allows~$L_\gamma$ to have atoms at other times.
\end{proof}

\begin{proof}[Proof of Theorem~\ref{thm:A}]
For the projection~$p(\gamma,\tau)=\gamma$, formula~\eqref{eq:45} gives
\begin{equation*}
 \frac{d(p\pp\mathfrak m_P)}{d\omega_P}(\gamma)
 =\int_0^1\ind_K(\pi(\gamma,\tau))|\dot S(\tau)|\dd\tau\,.
\end{equation*}
Thus we can restrict to the paths of Lemma~\ref{lem:nocross} without losing marked mass. Since~$\pi\pp\mathfrak m_P=|q|\res K$ and~$|q|(K\cap\mathcal G)=0$, we may also require~$\pi(\gamma,\tau)\in K\setminus\mathcal G$.

By~\eqref{eq:49} choose one~$h=h_i$ for which the marks with~$[t-h,t]\subset I_\gamma$ and~$C_P>0$ have mass greater than~$M_0/2$ in each family. Impose the preceding restrictions and~\eqref{eq:46}. The evaluations, inverse times and derivatives have Borel versions. Testing the Lebesgue point condition with rational radii and integrating in time gives Borel sets of admissible paths. By inner regularity in~$C([0,1];\R^3)\times[0,1]$, choose a compact set~$F_P$ of these marks in each family with~$\mathfrak m_P(F_P)>M_0/2$.

Both projections~$\pi(F_P)$ are compact subsets of~$K$. Since~$|q|(K)=M_0$, we have
\begin{equation*}
 \begin{aligned}
 |q|(\pi(F_P))&=\mathfrak m_P\big(\pi^{-1}(\pi(F_P))\big)\ge\mathfrak m_P(F_P)>M_0/2\,,\\
 |q|(\pi(F_H)\cap\pi(F_E))&\ge |q|(\pi(F_H))+|q|(\pi(F_E))-M_0>0\,.
 \end{aligned}
\end{equation*}
Fix~$(t,y)$ in this intersection and choose a mark in each~$F_P$ over~$(t,y)$. By~\eqref{eq:46} both labels equal~$z_*(t,y)$. With~$\epsilon_H=1$ and~$\epsilon_E=-1$, the inequalities~$C_H>0$ and~$C_E>0$ give
\begin{equation}\label{eq:50}
 y_H(t-h)<y-h\tan z_*(t,y)<y_E(t-h)\,.
\end{equation}
This contradicts~\eqref{eq:24} since~$(t,y)\notin\mathcal G$. Hence~$q=0$.

Proposition~\ref{prop:angle} and~\eqref{eq:6} now give~\eqref{eq:1} and~\eqref{eq:36} for~$C^2$ entropies. For a Lipschitz coefficient~$a$, use periodic mollifications~$a_j$ with~$\|a_j'\|_\infty\le\Lip(a)$ and normalize the primitives to agree at one point. They converge uniformly. The jump densities converge pointwise and are dominated in measure by~$3\Lip(a)\nu$ by~\eqref{eq:jumpbound}. Local convergence in total variation and uniqueness of the distributional limit prove the jump formula~\eqref{eq:1} and the domination~$|\muf|\le3\|a'\|_\infty\nu$ in~\eqref{eq:36} for~$C^{1,1}$ entropies.
\end{proof}

\paragraph{A single entropy.}
Lorent and Peng~\cite{LP18} used a laminate to show that the vanishing of one Jin--Kohn production does not imply rigidity. For an arbitrary fixed entropy~$\Phi$ with coefficient~$a$, we choose two states with the same normal flux. Fix~$0<\beta<\pi/2$. Define
\begin{equation*}
 D_\beta(c)=e_c\cdot\big(\Phi(e_{c+\beta})-\Phi(e_{c-\beta})\big)
 =-\int_{-\beta}^{\beta}a(c+t)\sin t\dd t\,.
\end{equation*}
The function~$D_\beta$ is continuous and has mean zero on~$\T$, since the integral of~$a(c+t)$ in~$c$ is independent of~$t$. Choose a zero~$c_0$ of~$D_\beta$ and put~$n=e_{c_0}$. On~$B_1$ set
\begin{equation*}
 m(x)=\cos\beta\,n+\sin\beta\,\sigma(x\cdot n)Rn\,,
\end{equation*}
where~$\sigma(t)=(-1)^j$ on~$2^{-j-1}<t<2^{-j}$ for~$j=0,1,\ldots$ and~$\sigma=1$ elsewhere. Both~$m$ and~$\Phi(m)$ depend only on~$x\cdot n$ and have constant normal component, so both divergences vanish in distributions. Across the lines~$x\cdot n=2^{-j}$,~$j\ge1$, the pair of normal flux differences for~$A,B$ alternates between a vector and its negative. Its norm is~$(2\sin\beta)^3/12$ by~\eqref{eq:jump-pair}. Near each line the two productions are the corresponding flux differences times length measure. For~$j\ge2$ the segments in~$B_{1/2}$ have lengths bounded below. Fix a nonzero component of the vector. If the corresponding production were a locally finite measure, its variation on~$\overline B_{1/2}$ would dominate the divergent sum of its variations on these disjoint segments.

\section{Proof of Theorem~\ref{thm:B} and sharpness}\label{sec:proofB}

The fourth-order estimate controls increments bounded away from zero. To recover the cubic weight in~\eqref{eq:51}, we must also control the contribution of arbitrarily small increments.

\subsection{A criterion in terms of small increments}\label{sec:cutoff}

We show that the vanishing of the truncated cubic increments in~\eqref{eq:2} is equivalent to concentration. The proof uses the localization and trace estimates of Sect.~\ref{sec:structure} and is independent of the curve comparison in Sect.~\ref{sec:exclude}.

\begin{proposition}\label{prop:criterion}
Under~\eqref{eq:eikonal} and local finiteness of~$M$, the following conditions are equivalent.
\begin{enumerate}
 \renewcommand{\theenumi}{\roman{enumi}}
 \renewcommand{\labelenumi}{(\theenumi)}
 \item\label{crit:all} All~$C^2$ entropy productions are concentrated on~$J_m$.
 \item\label{crit:odd} The productions of all smooth entropies that are odd up to a constant are concentrated on~$J_m$.
 \item\label{crit:limsup} The limit~\eqref{eq:2} holds on every compact~$K\subset\Omega$.
 \item\label{crit:liminf} For every compact~$K\subset\Omega$,
 \begin{equation}\label{eq:29}
  \lim_{\delta\downarrow0}\liminf_{r\downarrow0}
  \frac1r\avg_{B_r}\int_K \ind_{\{|\Delta_hm|\le\delta\}}|\Delta_hm|^3\dd x\dd h=0\,.
 \end{equation}
\end{enumerate}
\end{proposition}

\begin{proof}
\emph{(\ref{crit:liminf}) implies (\ref{crit:all}).} Fix a~$C^2$ entropy~$\Phi$. For~$v_r=se_c$ with~$s\ge1/2$, differentiation of~\eqref{eq:extension} gives
\begin{equation*}
 D\widetilde\Phi(se_c)=a(c)\operatorname{Id}+\frac{s-1}{s}a'(c)e_c\otimes Re_c\,.
\end{equation*}
The contribution of the first term to the divergence vanishes since~$\Div v_r=0$. The variance and the gradient satisfy
\begin{equation*}
 1-s^2\le C\avg_{B_r}|\Delta_hm(x)|^2\dd h,\qquad
 |\nabla v_r|\le\frac Cr\avg_{B_r}|\Delta_hm(x)|\dd h\,.
\end{equation*}
When~$s<1/2$, the variance is at least~$3/4$ and the derivative of the extension is bounded. In both cases H\"older's inequality gives
\begin{equation}\label{eq:30}
 |\Div\widetilde\Phi(v_r)(x)|\le\frac{C_\Phi}r\avg_{B_r}|\Delta_hm(x)|^3\dd h\,.
\end{equation}
Let~$K_0\subset D$ be compact and~$K$ a compact neighborhood inside~$\Omega$. Choose~$0\le\eta\le1$ smooth, supported in the interior of~$K$ and equal to one near~$K_0$. Test the divergence with smooth functions bounded in modulus by~$\eta$. On~$\{|\Delta_hm|>\delta\}$ use~$|\Delta_hm|^3\le\delta^{-1}|\Delta_hm|^4$. Taking the lower limit for the small increments and using Corollary~\ref{lem:localize} for the large ones gives
\begin{equation*}
 |\muf|(K_0)\le C_\Phi\left(
 \liminf_{r\downarrow0}\frac1r\avg_{B_r}\int_K
 \ind_{\{|\Delta_hm|\le\delta\}}|\Delta_hm|^3\dd x\dd h
 +\frac1\delta\int_J\eta\dd\nu\right)\,.
\end{equation*}
Here~$\Div\widetilde\Phi(v_r)\to\muf$ in distributions. Keep~$K,\delta$ fixed and shrink the support of~$\eta$ to~$K_0$. Then send~$\delta$ to zero using~\eqref{eq:29}. Inner regularity gives~(\ref{crit:all}).

\emph{(\ref{crit:odd}) implies (\ref{crit:limsup}).} Assume concentration for smooth entropies that are odd up to a constant. For~$0<\delta<\pi/8$ and~$K\subset U\Subset\Omega$, with~$K$ compact and~$U$ open, we claim
\begin{equation}\label{eq:31}
 A_K(\delta)\le24\int_{J\cap U}\ell^2\min\{\ell,\delta\}\dd\HH\,.
\end{equation}

Let~$\chi(x,s)=\ind_{\{m(x)\cdot v(s)>0\}}$ and~$F_s(x)=v(s)\chi(x,s)$. In Sect.~\ref{sec:flows} we wrote~$m=Rv(z)$. Thus~$\chi=\ind_{\{s\in(z,z+\pi)\}}$ on the circle. For smooth~$\varphi$ the integral~$\int_\T\varphi(s)F_s\dd s$ is odd up to a constant and has coefficient~$\lambda(z)=-(\varphi(z)+\varphi(z+\pi))$. The jump formula for these entropies gives
\begin{equation}\label{eq:32}
 \Div_xF_s=\partial_s\sigma,\qquad
 \sigma(dx,ds)=(\HH\res J)(dx)\,w_x(s)\dd s,\qquad
 w_x(s)=W_x(s)+W_x(s-\pi)\,.
\end{equation}
By~\eqref{eq:14},
\begin{equation*}
 \|w_x\|_1=4(\sin\beta-\beta\cos\beta)\le\ell^3/2,\qquad
 \|w'_x\|_1=4(1-\cos\beta)\le\ell^2\,.
\end{equation*}
By~\eqref{eq:6}, $\ell^3$ is locally integrable on~$J$ with respect to~$\HH$. The bound for~$\|w'_x\|_1$ involves the lower power~$\ell^2$.

Following the interaction method of~\cite{GL}, we localize in the difference of the two angles. Put~$d=2\delta$ and define the odd, $\pi$-periodic kernel
\begin{equation*}
 k_d(u)=\sgn(\sin2u)\ind_{\{\dist(u,\pi\mathbb Z)<d\}}\,.
\end{equation*}
It satisfies~$\|k_d\|_1=4d$ and~$|Dk_d|(\T)=8$. All angular integrals and convolutions use unnormalized Lebesgue measure. For an angular kernel~$k$ let
\begin{equation*}
 \Xi_k(x,h)=\iint_{\T^2} k(t-s)
          \det(\Delta_h F_s(x),\Delta_h F_t(x))\dd s\dd t\,.
\end{equation*}
If~$\alpha\in[0,\pi]$ is the shorter angle between the two states, $\Delta_h\chi$ is the difference of the indicators of two antipodal arcs of length~$\alpha$. For a shift~$u\in[0,\pi/2]$, the correlation equals~$\bigl(2(\alpha-u)_+-2(\alpha-\pi+u)_+\bigr)$. The first term counts overlaps of equal signs and the second counts those of opposite signs. Using~$\det(v(s),v(t))=\sin(t-s)$ and the symmetries under reflection and translation by~$\pi$ gives
\begin{equation*}
 \Xi_{k_d}=8\int_0^d\sin u\big[(\alpha-u)_+-(\alpha-\pi+u)_+\big]\dd u\ge0\,.
\end{equation*}
When~$|\Delta_hm|\le\delta$, we have~$\alpha\le\pi\delta/2\le d$ and
\begin{equation*}
 \Xi_{k_d}=8(\alpha-\sin\alpha)\ge\frac{4}{3}|\Delta_hm|^3\,.
\end{equation*}
Indeed, the derivative of~$\alpha-\sin\alpha-(2\sin(\alpha/2))^3/6$ equals~$2\sin^2(\alpha/2)(1-\cos(\alpha/2))$.

Take~$0\le\eta\le1$ in~$C_c^\infty(U)$ equal to one near~$K$. Smooth~$k_d$ on the circle with an even nonnegative kernel of mass one to obtain~$k$. Mollify~$F_s,\sigma$ in space at radius~$\eps$. For each pair of angles apply~\eqref{eq:8} to the pair of fluxes and integrate against~$k(t-s)$. For a translation of length~$\tau$ in direction~$e$, antisymmetry combines the source terms into
\begin{equation*}
 2\iint_{\T^2} k(t-s)\Big[
 \partial_s\sigma^\eps(x,s) F_t^\eps(x+\tau e)
 -\partial_s\sigma^\eps(x+\tau e,s) F_t^\eps(x)\Big]\cdot Re\dd s\dd t\,.
\end{equation*}
The angular derivatives act by duality. Equivalently, one may first mollify both sides of~\eqref{eq:32} in the angle and then remove that smoothing against the smooth kernel~$k$.

Transfer the derivative to~$k$ and test with~$\eta$. Since~$|F_t^\eps|\le1$, the sum of the absolute values of the two tested terms is at most
\begin{equation}\label{eq:33}
 4\int_{J\cap U}\|k'*w_x\|_1\dd\HH(x)
 \le16\int_{J\cap U}\min\{\ell^3,d\ell^2\}\dd\HH\,.
\end{equation}
For the first bound, take~$\tau+\eps<\dist(\supp\eta,U^c)$ and integrate the spatial mollifier against the jump measure. For the second, at each jump use the smaller of~$\|k'\|_1\|w_x\|_1$ and~$\|k\|_1\|w'_x\|_1$.

Both spatial divergence terms in~\eqref{eq:8} contain a translated difference. After testing, they are bounded uniformly in both smoothing parameters and the direction by
\begin{equation*}
 C\|\nabla\eta\|_\infty\sup_{|z|\le|h|}
 \int_U\int_\T|\chi(x+z,s)-\chi(x,s)|\dd s\dd x=o(1)\,.
\end{equation*}
Integrate in~$\tau$ from zero to~$|h|$ and divide by~$|h|$. For fixed~$h$ remove the spatial smoothing and then the kernel smoothing, using~$L^1$ convergence and boundedness. Taking the upper limit as~$h\to0$ and using positivity and the cubic lower bound gives~\eqref{eq:31}.

A second integration by parts gives a further bound when~$\delta$ is small compared with~$\ell$. The primitive~$P_d(u)=-(d-\dist(u,\pi\mathbb Z))_+$ satisfies~$P_d'=k_d$ and~$\|P_d\|_1=2d^2$. The second derivative of~$W_x$ has an interior cosine density and two endpoint atoms of modulus~$\sin\beta$ each. Hence~$\|D^2W_x\|=4\sin\beta$ and~$\|D^2w_x\|\le4\ell$. Transferring one more derivative gives~$\|k'*w_x\|_1\le8d^2\ell$. Combining the three bounds pointwise and shrinking~$U$ to~$K$ after passing to the limit gives
\begin{equation}\label{eq:34}
 A_K(\delta)\le3\int_{J\cap K}
 \min\{4\ell^3,8\delta\ell^2,32\delta^2\ell\}\dd\HH\,.
\end{equation}

By~\eqref{eq:6} and dominated convergence,~\eqref{eq:34} yields~\eqref{eq:2}.

\emph{(\ref{crit:limsup}) implies (\ref{crit:liminf}).} For~$0<|h|\le r$, the increment integral divided by~$r$ is bounded by the same integral divided by~$|h|$. Averaging over~$h\in B_r$, taking the lower limit in~$r$, and then letting~$\delta\downarrow0$ gives~\eqref{eq:29} from~\eqref{eq:2}.

\emph{(\ref{crit:all}) implies (\ref{crit:odd}).} Every smooth entropy that is odd up to a constant belongs to the~$C^2$ class.
\end{proof}

Theorem~\ref{thm:A} and Proposition~\ref{prop:criterion} give~\eqref{eq:2}. This allows us to recover the cubic weight from the polynomial~$P$ in~\eqref{eq:5}.

\subsection{The exact directional limit}\label{sec:direction}

We first use the signed source term in~\eqref{eq:8} to compute the limit for the weight~$P$. We then integrate across the jump set to determine the order of the traces in~\eqref{eq:51}. Finally, we use~\eqref{eq:2} to pass from~$P$ to the cubic weight.

For~$\eta\in C_c(\Omega)$ and~$k\in\overline B_1$ let~$G_r(k)=r^{-1}\int_{\Omega\cap(\Omega-rk)}\eta P(|\Delta_{rk}m|)\dd x$.

\begin{lemma}\label{lem:polynomial}
Uniformly for~$k\in\overline B_1$,
\begin{equation}\label{eq:52}
 G_r(k)\longrightarrow G(k):=\int_J\eta(x)|k\cdot n|P(\ell)\dd\HH(x)\,.
\end{equation}
\end{lemma}
\begin{proof}
Take~$\eta$ smooth first. Multiply the integrated identity~\eqref{eq:8} by an arbitrary~$\varphi\in C(\overline B_1)$ and integrate in~$k$. The convergence argument of Lemma~\ref{lem:interact} gives, with~$e_k=k/|k|$ away from zero and~$V_e(x)=(A(m(x))\cdot Re,B(m(x))\cdot Re)$,
\begin{equation}\label{eq:53}
 \begin{aligned}
 \int_{B_1}\varphi(k)G_r(k)\dd k
 &=\int_\Omega\eta(x)\dd M(x)\wedge
       \int_0^1\!\!\int_{B_1}\varphi(k)|k|\\
 &\quad{}\times\big[V_{e_k}(x+\lambda rk)-V_{e_k}(x-\lambda rk)\big]\dd k\dd\lambda
       +o(1)\,.
 \end{aligned}
\end{equation}
For fixed~$\lambda>0$ the inner integral tends to zero at~$\nu$-almost every point of~$D$ by~\eqref{eq:3}. At a jump, the two half-ball traces allow us to replace the square bracket in~$L^1(dk)$ by~$\sgn(k\cdot n)[V_{e_k}]$, where the brackets now denote the jump. The error is bounded by a constant times the two mean deviations on half-balls of radius~$\lambda r$. On~$J$ the density of~$M$ satisfies
\begin{equation*}
 ([A]\cdot n,[B]\cdot n)\wedge([A]\cdot Re_k,[B]\cdot Re_k)
 =(n\cdot e_k)P(\ell)\,.
\end{equation*}
The factor~$|k|\sgn(k\cdot n)$ gives precisely~$|k\cdot n|P(\ell)$. Dominated convergence with respect to~$d\nu\dd\lambda$ proves convergence against~$\varphi$.

Fix a compact set~$K\subset\Omega$ and choose a neighborhood~$U\Subset\Omega$ of~$K$. By~\eqref{eq:37} and the proof of Corollary~\ref{lem:localize}, $\int_U|\Delta_zm|^4\dd x\le C_K|z|$ for small~$z$. Write~$\|\cdot\|_4$ for the~$L^4(K)$ norm. For~$k\in\overline B_1$ set~$d_k=|\Delta_{rk}m|$. Then~$\|d_k\|_4\le C_Kr^{1/4}$. For small~$r$ we have~$K+rk'\subset U$ for every~$k'\in\overline B_1$. The change of variables~$y=x+rk'$ gives
\begin{equation*}
 \|d_k-d_{k'}\|_4\le\|m(\cdot+rk)-m(\cdot+rk')\|_4
 \le C_K(r|k-k'|)^{1/4}\,.
\end{equation*}
Using~$|P(s)-P(t)|\le C(s^3+t^3)|s-t|$ on~$[0,2]$ and H\"older's inequality, we obtain
\begin{equation*}\tag{\ref*{eq:53}a}\label{eq:weight-continuity}
 \begin{aligned}
 \frac1r\int_K|P(d_k)-P(d_{k'})|\dd x
 &\le\frac Cr\big(\|d_k\|_4^3+\|d_{k'}\|_4^3\big)\|d_k-d_{k'}\|_4\\
 &\le\frac{C_K}r\,r^{3/4}(r|k-k'|)^{1/4}
 =C_K|k-k'|^{1/4}\,.
 \end{aligned}
\end{equation*}
Taking~$K=\supp\eta$ gives~$|G_r(k)-G_r(k')|\le C_\eta|k-k'|^{1/4}$. By~\eqref{eq:53} and continuity, every uniform subsequential limit agrees with~$G$ on~$\overline B_1$. Equicontinuity and boundedness give~\eqref{eq:52}. The same local mass bound allows uniform approximation of continuous~$\eta$ by smooth tests.
\end{proof}

Hashash and Poliakovsky~\cite{HP} used translations transverse to rectifiable graph pieces to estimate jump sizes. Here we also need the order of the two traces. The half-ball traces are two-dimensional averages. To use them for a prescribed direction~$e$, we average over the transverse coordinate of a graph.

\begin{lemma}\label{lem:strip}
Let~$x(s)=sRe+g(s)e$, $s\in E$, be a compact piece of~$J$ with~$E\subset\R$ compact, $g$ of class~$C^1$ on a neighborhood, and~$e\cdot n>0$. Suppose that the normal and the two half-ball traces exist at each point of the piece, the normal is that of the graph, and the traces are continuous on the piece. Then, as~$r\downarrow0$,
\begin{equation}\label{eq:54}
 \int_E\int_0^1 |m(x(s)\pm tre)-m^\pm(x(s))|\dd t\dd s\longrightarrow0\,.
\end{equation}
\end{lemma}
\begin{proof}
Consider the plus sign. Multiplying the inner integral by~$|E\cap(s-r,s+r)|/(2r)$ costs~$o(1)$ by the density theorem and boundedness. Write that factor as an average in~$\sigma\in E$ with~$|\sigma-s|<r$. Uniform continuity permits replacing~$m^+(x(s))$ by~$m^+(x(\sigma))$. Exchange the integrations. For fixed~$\sigma$, the map~$(s,t)\mapsto x(s)+tre$ has absolute Jacobian~$r$, so the inner integral is at most
\begin{equation*}
 \frac1{2r^2}\int_{B_{Cr}(x(\sigma))\cap\{x\cdot e>g(x\cdot Re)\}}
       |m(x)-m^+(x(\sigma))|\dd x\,.
\end{equation*}
Inside this ball the graph side and the positive tangent half-plane differ on a set of area~$o(r^2)$. The last expression tends to zero by the trace property and is uniformly bounded. Dominated convergence proves the result. For the negative sign the same change of variables uses the region below the graph and the negative trace.
\end{proof}

\begin{proof}[Proof of Theorem~\ref{thm:B}]
\emph{Ordered pairs for the polynomial weight.}
First take~$\psi\ge0$ and replace both cubic weights in~\eqref{eq:51} by~$P$. By the~$C^1$ covering of countably rectifiable sets~\cite{Simon}, countably many~$C^1$ curves cover~$J$ up to a length-null set. At~$\HH$-almost every point of~$J\cap\{\ell>0\}$ on each curve, the jump normal agrees up to sign with the normal to the curve. At such points with~$e\cdot n\ne0$, the implicit function theorem gives the graph representation of Lemma~\ref{lem:strip}. Orient each graph so that~$e\cdot n>0$. Remove earlier pieces successively. By Lusin's theorem and inner regularity we can select disjoint compact subsets with continuous traces as in Lemma~\ref{lem:strip}, exhausting the measure~$P(\ell)\HH\res J$ on the transverse part locally.

On one such piece take the strip~$x=x(s)-tre$, $0<t<1$. Its endpoints in the increment are at offsets~$-tr$ and~$(1-t)r$. The Jacobian cancels~$1/r$, so~\eqref{eq:54} and uniform continuity give the limiting strip contribution
\begin{equation*}
 \int_{x(E)}\psi(x,m^e_{\rm in},m^e_{\rm out})|e\cdot n|P(\ell)\dd\HH\,,
\end{equation*}
since~$ds=|e\cdot n|\dd\HH$. For any finite collection of disjoint compact pieces these strips are disjoint for small~$r$. Taking the supremum over finite collections gives the desired lower limit. For a nonnegative compactly supported~$\eta$ equal to one on the spatial support of~$\psi$, apply the lower bound also to~$\|\psi\|_\infty\eta-\psi$. The total limit~\eqref{eq:52} gives the matching upper bound. Linearity removes the sign restriction.

\emph{Uniformity in the direction.}
Let~$e_j\to e$ in~$\Sone$ and~$r_j\downarrow0$. Take~$K$ to be the spatial support of~$\psi$. For each~$j$ we keep~$\psi(x,m(x),m(x+r_je_j))$ fixed and replace~$e_j$ by~$e$ in the weight. By~\eqref{eq:weight-continuity} the error is at most~$C_K\|\psi\|_\infty|e_j-e|^{1/4}$. To change the last argument of~$\psi$, fix~$\gamma>0$. Where~$|m(x+r_je_j)-m(x+r_je)|\le\gamma$, use the modulus of continuity of~$\psi$ and the bounded local mass. On the complement, the fourth-power bound and boundedness of~$P$ on~$[0,2]$ give an error of at most~$C_\psi\gamma^{-4}|e_j-e|$. Send~$j\to\infty$ and then~$\gamma\downarrow0$. The limiting expression is continuous in direction because the order can switch only where the projection weight vanishes. Compactness gives uniformity.

\emph{Changing the weight.}
Let~$\chi_\delta$ be continuous, zero on~$[0,\delta/2]$, one on~$[\delta,2]$, with values in~$[0,1]$. Use the polynomial formula with the continuous test
\begin{equation*}
 \psi(x,a,b)\chi_\delta(|a-b|)\frac{|a-b|^3}{P(|a-b|)}\,,
\end{equation*}
extended by zero on the diagonal. The upper limit of the error on the left is at most~$\|\psi\|_\infty A_K(\delta)$ for the compact spatial support~$K$. This tends to zero by Proposition~\ref{prop:criterion} and Theorem~\ref{thm:A}. On the right use~\eqref{eq:6} and dominated convergence, uniformly in direction. This proves~\eqref{eq:51}. Taking a continuous cutoff equal to one near any fixed compact set bounds its normalized cubic increments in every direction. This is the local~$B^{1/3}_{3,\infty}$ estimate.

\emph{The threshold.}
For any compact~$K\subset\Omega$ the open- and closed-set inequalities for the measures in~\eqref{eq:51} give
\begin{equation}\label{eq:55}
 \begin{aligned}
 \max_{e\in\Sone}\int_{J\cap K^\circ\cap\{\ell<\delta\}}
   |e\cdot n|\ell^3\dd\HH
 &\le A_K(\delta)\\
 &\le\max_{e\in\Sone}\int_{J\cap K\cap\{\ell\le\delta\}}
    |e\cdot n|\ell^3\dd\HH\,.
 \end{aligned}
\end{equation}
For the lower bound fix a direction. For the upper bound take a sequence realizing the upper limit and pass to a subsequence of convergent directions. In each case first localize by a continuous cutoff equal to one near~$K$. The maxima exist by continuity. This proves~\eqref{eq:56}. For~$m(x)=(c,\sqrt{1-c^2}\,\sgn x_1)$, $|c|<1$, take a rectangle straddling~$x_1=0$ and translate normally. A strip of width~$|h|$ crosses the jump, giving equality whenever~$\delta\ge2\sqrt{1-c^2}$.
\end{proof}

The two bounds in~\eqref{eq:55} coincide if~$\ell^3\HH\res J$ assigns zero mass to~$\partial K\cup(K\cap\{\ell=\delta\})$. For a relatively compact Borel set~$K$ the upper bound holds with~$\overline K$ in place of~$K$ on the right. 

For the vortex~$m(x)=Rx/|x|$, all entropy productions vanish off the center by the chain rule and the flux through a circle of radius~$r$ is~$O(r)$. The integral of a cubic increment over a fixed interior disk is~$O(|h|^2)$, by using boundedness on~$B_{2|h|}$ and~$C|h|/|x|$ for the increment outside it.

\begin{proof}[Proof of Corollary~\ref{cor:regularity}]
\emph{An estimate uniform in the translation.}
For powers below three we need to integrate the angular estimate in Sect.~\ref{sec:cutoff} over the cutoff parameter before letting the translation tend to zero. Fix a compact set~$K\subset U\Subset\Omega$, with~$U$ open, and choose~$0\le\eta\le1$ in~$C_c^\infty(U)$ equal to one near~$K$. Set~$h_0=\tfrac12\dist(\supp\eta,U^c)$. For~$0<d<\pi/4$ put~$L_d(z)=\min\{z^3,d^2z\}$ for~$z\ge0$. We claim that
\begin{equation}\label{eq:scale}
 \sup_{0<|h|<h_0}\frac1{|h|}\int_K L_d(|\Delta_hm|)\dd x
 \le C\int_{J_m\cap U}L_d(\ell)\dd\HH+C d^2\|\nabla\eta\|_1\,,
\end{equation}
with an absolute constant~$C$.

Let~$\alpha$ be the shorter angle between~$m(x)$ and~$m(x+h)$. In the integral for~$\Xi_{k_d}$ in Sect.~\ref{sec:cutoff}, the difference of the two positive parts is nonnegative and is at least~$\alpha-2u\ge\alpha/2$ for~$0<u<\min\{\alpha,d\}/4$. Since~$\sin u\ge2u/\pi$ on this interval and~$|\Delta_hm|\le\alpha$, we obtain
\begin{equation*}
 \Xi_{k_d}(x,h)\ge\frac{\alpha}{4\pi}\min\{\alpha,d\}^2
 \ge\frac1{4\pi}L_d(|\Delta_hm(x)|)\,.
\end{equation*}
Use the spatial and angular mollifications in the proof of Proposition~\ref{prop:criterion}, with spatial radius~$\eps<h_0$. For the smoothed kernel~$k$, the two bounds~$\|k'*w_x\|_1\le4\ell^3$ and~$\|k'*w_x\|_1\le8d^2\ell$ used in~\eqref{eq:33} and~\eqref{eq:34} bound the source terms by the first term on the right of~\eqref{eq:scale}.

To estimate the spatial derivatives in~\eqref{eq:8}, fix a unit vector~$b$. The function~$g(s)=F_s(x)\cdot b$ has angular variation at most~$\pi+2$, since the indicator in~$F_s$ selects a semicircle and each endpoint contributes at most one. This bound persists under spatial translation and mollification. The primitive~$P_d$ of~$k_d$ therefore gives
\begin{equation*}
 \|k_d*g\|_1=\|P_d*D_sg\|_1\le2d^2(\pi+2)\,.
\end{equation*}
The same estimate holds for~$k$ by smoothing~$P_d$ in the angle. Expand the determinants in the spatial terms of~\eqref{eq:8}. Since~$k$ is odd, we can interchange the angles up to a sign and bound each term by
\begin{equation*}
 \left|\iint_{\T^2}k(t-s)f(s)g(t)\dd s\dd t\right|
 \le\|f\|_\infty\|k*g\|_1\le4d^2(\pi+2)\,,
\end{equation*}
where~$g$ is a component of a spatially mollified flux as above and~$f$ is a component or a difference of two components, so~$|f|\le2$. Testing the derivatives against~$\eta$ thus costs at most~$Cd^2\|\nabla\eta\|_1$ for each translation length~$0\le\tau\le|h|$. Integrate in~$\tau$ and divide by~$|h|$. For fixed~$h,d$ remove the spatial mollification and then the angular mollification as in Sect.~\ref{sec:cutoff}. The lower bound for~$\Xi_{k_d}$ gives~\eqref{eq:scale}.

\emph{Powers between one and three.}
Let~$1<p<3$ and assume that~$\lambda_p$ is locally finite. For~$0<\delta<\pi/4$, splitting the integral at~$t=z$ when~$z\le\delta$ gives
\begin{equation*}
 H_{p,\delta}(z):=(p-1)\int_0^\delta t^{p-4}L_t(z)\dd t
 =\begin{cases}
 \displaystyle\frac{2z^p-(p-1)z^3\delta^{p-3}}{3-p} &\quad\text{if }0\le z\le\delta\,,\\[5pt]
 \delta^{p-1}z &\quad\text{if }z>\delta\,.
 \end{cases}
\end{equation*}
Hence~$z^p\ind_{\{z\le\delta\}}\le H_{p,\delta}(z)\le2z^p/(3-p)$ and~$H_{p,\delta}(z)\to0$ for each~$z$ as~$\delta\downarrow0$. Apply~\eqref{eq:scale} with~$d=t$ at fixed~$h$, integrate with weight~$(p-1)t^{p-4}$ and then take the supremum in~$h$. Tonelli's theorem gives
\begin{equation}\label{eq:power-tail}
 \sup_{0<|h|<h_0}\frac1{|h|}\int_K\ind_{\{|\Delta_hm|\le\delta\}}|\Delta_hm|^p\dd x
 \le C\int_{J_m\cap U}H_{p,\delta}(\ell)\dd\HH+C\delta^{p-1}\|\nabla\eta\|_1\,.
\end{equation}
The right-hand side tends to zero by dominated convergence. For fixed~$\delta$, the bound~$z^p\le\delta^{p-3}z^3$ for~$z>\delta$ and Theorem~\ref{thm:B} control the remaining increments. This proves the local Besov bound.

Choose a continuous nondecreasing function~$\zeta$ on~$[0,\infty)$ equal to zero on~$[0,1/2]$ and to one on~$[1,\infty)$. In~\eqref{eq:51} use the test
\begin{equation*}
 \psi(x,a,b)\zeta(|a-b|/\delta)|a-b|^{p-3}\,,
\end{equation*}
extended by zero for~$a=b$. Choose~$K$ to contain the spatial projection of~$\supp\psi$. Up to the factor~$\|\psi\|_\infty$, the errors in removing the cutoff are bounded by the left-hand side of~\eqref{eq:power-tail} and by~$\lambda_p(K\cap\{\ell\le\delta\})$, respectively. Both tend to zero uniformly in direction.

Conversely, suppose that~$m\in B^{1/p}_{p,\infty,\loc}$. For any compact~$K$ take~$\psi(x,a,b)=\eta(x)$ in the cutoff test, with~$\eta$ as at the start of the proof. Since~$0\le\zeta\le1$, the local Besov bound on~$\supp\eta$ controls the left-hand side of~\eqref{eq:51} independently of~$\delta$. On the right, let~$\delta\downarrow0$ by monotone convergence and sum over the two coordinate directions. Since~$|n_1|+|n_2|\ge1$, we obtain~$\lambda_p(K)<\infty$. For~$p>3$ the weight~$|a-b|^{p-3}$ is continuous, so~\eqref{eq:51} applies directly. The bounds for~$p\ge3$ follow from~$z^p\le2^{p-3}z^3$ on~$[0,2]$.

\emph{The endpoint.}
If~$\lambda_1$ is locally finite, divide~\eqref{eq:scale} by~$d^2$ and let~$d\downarrow0$ at fixed~$h$. Since~$L_d(z)/d^2\uparrow z$, we have
\begin{equation*}
 \frac1{|h|}\int_K|\Delta_hm|\dd x
 \le C\lambda_1(U)+C\|\nabla\eta\|_1\qquad(0<|h|<h_0)\,.
\end{equation*}
Passing to distributional derivatives in the two coordinate directions gives~$m\in BV_\loc$. For a~$BV_\loc$ field, integrating the derivative of its mollification along line segments and passing to the limit gives~$\|\Delta_hm\|_{L^1(K)}\le |h|\,|Dm|(U)$ for small~$h$. Applying this to~$h$ and~$-h$ gives the second difference bound.

Finally, suppose that~$m\in B^1_{1,\infty,\loc}$ and fix~$e\in\Sone$. We claim that
\begin{equation}\label{eq:second-jump}
 2\int_{J_m}\eta\,|e\cdot n|\ell\dd\HH
 \le\liminf_{r\downarrow0}\frac1r\int\eta(x)
 |m(x+re)-2m(x)+m(x-re)|\dd x\,.
\end{equation}
On a compact graph piece as in Lemma~\ref{lem:strip} write~$x=x(s)+tre$ with~$-1<t<1$. The three offsets in units of~$r$ are~$t+1,t,t-1$. Applying~\eqref{eq:54} at scale~$2r$ gives convergence in~$L^1(E\times(-1,1))$ to the corresponding traces. For~$-1<t<0$ the limiting triple is~$(m^+,m^-,m^-)$ and for~$0<t<1$ it is~$(m^+,m^+,m^-)$. Each interval contributes~$\ell$ per unit projected length. The Jacobian is~$r$ and~$\eta(x)$ converges uniformly to~$\eta(x(s))$. Sum over finitely many disjoint compact pieces, whose strips are disjoint for small~$r$. On~$\{\ell\ge1/N\}$ we have~$\lambda_1\le N^2\lambda_3=12N^2\nu$ by~\eqref{eq:36}. We can therefore exhaust the transverse part of this set in~$J_m\cap\supp\eta$ as in the proof of Theorem~\ref{thm:B} and then let~$N\to\infty$. This proves~\eqref{eq:second-jump}. The second difference bound and the two coordinate directions now give~$\lambda_1(K)<\infty$.
\end{proof}

\subsection{Small angular changes at the critical exponent}\label{sec:angles}

For~$p=2+\alpha$ with~$0<\alpha<1$, Lamy and Marconi~\cite{LM} obtained the factor~$\delta^{1-\alpha}$ in their estimate of the angular variation. At~$p=3$ this factor equals one. We first restrict the spatial contribution to the region outside jumps whose two traces form an angle larger than~$\delta$. On this region we keep the angular variation at times when its atom on the trajectory has mass at most~$\delta$. Proposition~\ref{prop:smallangle} evaluates the resulting mass using the jump formula~\eqref{eq:1}.

Fix a~$C^{1,1}$ subdomain~$U\Subset\Omega$ and an auxiliary time~$T_0>0$. Marconi~\cite{Mar} studied the Lagrangian representation of solutions of the eikonal equation. By Theorem~\ref{thm:B} and~\eqref{eq:32}, the restriction of~$m$ to~$U$ satisfies the hypotheses of the representation theorem in~\cite{LM}. Among the measures~$\sigma$ satisfying~$\Div_xF_s=\partial_s\sigma$ on~$U\times\T$, let~$\sigma_{\min}$ minimize the total variation.

Let~$\omega$ be a minimal Lagrangian representation on the space~$\Gamma$ of trajectories~$\gamma=(\gamma_x,\gamma_s)$ with lifetime~$I_\gamma\subset(0,T_0)$. The spatial velocity is~$v(\gamma_s)$ and the angle has bounded variation. At each~$t\in(0,T_0)$ the time-$t$ evaluation of~$\omega$ restricted to trajectories with~$t\in I_\gamma$ has distribution~$\chi(x,s)\dd x\dd s$. These trajectories differ from the arcs constructed in Sect.~\ref{sec:flows}. We write~$\pi_x(x,s)=x$.

By~\cite{LM}, the measure~$dt\otimes|\sigma_{\min}|$ on~$(0,T_0)\times U\times\T$ is the integral against~$\omega$ of the angular variation measures on the completed trajectory graphs. At a jump one inserts the oriented shortest angular arc, counting its intrinsic length. At other times the non-atomic variation is carried by the graph with its time coordinate retained. These parts are mutually singular on each trajectory. Projecting to space therefore gives
\begin{equation}\label{eq:trajectory}
 \frac1{T_0}\int_\Gamma(\gamma_x)\pp|D\gamma_s|\dd\omega(\gamma)
 =(\pi_x)\pp|\sigma_{\min}|\,.
\end{equation}

Let~$J^\delta=\{x\in J_m:2\beta(x)>\delta\}$, where~$2\beta$ is the shorter angular separation of the two traces. For a Borel set~$G\subset U$ we normalize the trajectory integral by the length~$T_0$ of the auxiliary time interval and define
\begin{equation}\label{eq:small-angle-mass}
 \mathcal L_\delta(G)=\frac1{T_0}\int_\Gamma |D\gamma_s|
 \big(\{t\in I_\gamma:\gamma_x(t)\in G\setminus J^\delta,\
                    |D\gamma_s|(\{t\})\le\delta\}\big)\dd\omega\,.
\end{equation}

\begin{proposition}\label{prop:smallangle}
For every Borel set~$G\subset U$ and every~$0<\delta<\pi/8$,
\begin{equation}\label{eq:58}
 \mathcal L_\delta(G)=4\int_{G\cap J_m\cap\{2\beta\le\delta\}}
              (\sin\beta-\beta\cos\beta)\dd\HH\,.
\end{equation}
With~$d_\delta=2\sin(\delta/2)$ and~$S_\delta(G)=\int_{G\cap J_m\cap\{\ell\le d_\delta\}}\ell^3\dd\HH$,
\begin{equation}\label{eq:59}
 \frac{1}{6} S_\delta(G)\le\mathcal L_\delta(G)\le\frac{1}{2} S_\delta(G),\qquad
 \mathcal L_\delta(G)=\left(\frac{1}{6}+O(\delta^2)\right)S_\delta(G)\,,
\end{equation}
where the constant in~$O(\delta^2)$ is independent of~$G$.
\end{proposition}

\begin{proof}
The solution in~\eqref{eq:32} is carried by jumps. Any other solution differs from it by~$\lambda(dx)\dd s$ for a signed measure~$\lambda$, since every zero-mean smooth angular test is a periodic derivative. Minimality leaves no mass off~$J_m$. On small jumps the part of~$\lambda$ singular with respect to~$\HH\res J_m$ can only increase the norm. For the density one must minimize~$\int_\T |w_x(s)+d|\dd s$ with respect to~$d$. The two support arcs have total length~$4\beta<\pi$ there. The increase on the zero set for~$d\ne0$ strictly exceeds any possible decrease on the support. Thus the minimizer on this part is precisely~\eqref{eq:32}. The local replacement is admissible because it changes the solution by a measure constant in angle.

Before projecting as in~\eqref{eq:trajectory}, apply the variation identity on the completed graphs to the set of~$(t,x,s)$ with~$x\in U\cap J_m$, $2\beta(x)\le\delta$ and~$s\notin\supp w_x$. This set has zero measure under~$dt\otimes|\sigma_{\min}|$. Hence for~$\omega$-almost every trajectory, each vertical arc over such a point~$x$ has zero length outside~$\supp w_x$. Since the support is closed, any point of the arc outside it would give a subarc of positive length there. By connectedness the arc lies in one of the two disjoint support arcs and has length at most~$2\beta(x)\le\delta$. The non-atomic part passes the same selection automatically. Equation~\eqref{eq:trajectory} now gives~\eqref{eq:58} by the formula for~$\|w_x\|_1$.

For the lower bound in~\eqref{eq:59}, $\sin\beta-\beta\cos\beta-\sin^3\beta/3$ vanishes at zero and has derivative~$\sin\beta(\beta-\sin\beta\cos\beta)\ge0$. The upper bound follows from~\eqref{eq:jumpbound} and the asymptotic formula by Taylor expansion at zero.
\end{proof}

For compact sets~$K,K'\subset U$ with~$K\subset(K')^\circ$ and~$d_\delta<d'\le2$ we obtain
\begin{equation}\label{eq:60}
 A_K(d_\delta)\le S_\delta(K)\le6\mathcal L_\delta(K),\qquad
 \mathcal L_\delta(K)\le\frac\pi4 A_{K'}(d')\,.
\end{equation}
Indeed, average the lower bound of~\eqref{eq:55} in direction, using the mean value~$2/\pi$ of~$|e\cdot n|$. The enlarged threshold includes the atom at~$d_\delta$. Plane jumps of angle tending to zero give sharpness of the factor six.

\paragraph{The small-angle estimate at the endpoint.}
To see how the exponent~$1-\alpha$ arises, take~$k=2\lfloor\pi/(4\delta)\rfloor$ and~$0<\alpha\le1$. We test with the real and imaginary parts of~$\varphi(s)=k^{-\alpha}e^{iks}$. The bound~$|\varphi(s+u)-\varphi(s)|\le k^{-\alpha}\min(2,k|u|)$ gives a uniform~$C^\alpha$ norm. The corresponding entropy is odd up to a constant and has uniformly bounded~$C^{1,\alpha}$ norm. By the kinetic equation,
\begin{equation*}
 \Phi_\varphi(m)=\int_\T\varphi(s)F_s\dd s\,,\qquad
 \Div\Phi_\varphi(m)=-ik^{1-\alpha}\int_\T e^{iks}\sigma_{\min}(dx,ds)\,.
\end{equation*}
At a small jump, multiplying by the inverse phase at the center of one arc and removing the common sign gives real part at least~$\cos(k\delta/2)\ge1/\sqrt2$ times the fiber mass. The other arc has the same phase because~$k$ is even. With~$\nu_{\min}=(\pi_x)\pp|\sigma_{\min}|$, this gives, for~$G\subset U\setminus J^\delta$ Borel,
\begin{equation}\label{eq:fourierbound}
 \nu_{\min}(G)\le\sqrt2\, k^{\alpha-1}
 (|\mu_{\Re\Phi_\varphi}|+|\mu_{\Im\Phi_\varphi}|)(G)
 \le C\delta^{1-\alpha}\sup_\Phi|\muf|(G)\,.
\end{equation}
The supremum is taken over smooth entropies that are odd up to a constant and have~$C^{1,\alpha}$ norm at most one. The constant~$C$ is independent of~$\alpha$ and~$\delta$. In~\cite{LM} the supremum of measures allows a different entropy on each member of a Borel partition of~$G$. In~\eqref{eq:fourierbound} the same two real tests work on all of~$G$, so the supremum of the individual masses suffices.

The structure of~$\sigma_{\min}$ under the critical Besov assumption explains the loss at~$\alpha=1$. At~$\nu_{\min}$-almost every point outside~$J_m$, the normalized angular measure described in~\cite{LM} consists of two antipodal atoms of equal mass and the same sign. Since~$k$ is even, the normalized Fourier coefficient has modulus one. Thus for~$\alpha=1$ the total variation of the complex production on~$U\setminus J_m$ would equal the entire mass of~$\nu_{\min}$ there. The decay in~\eqref{eq:58} follows because the curve comparison in Sect.~\ref{sec:exclude} rules out this mass.

\subsection{Two examples at the threshold}\label{sec:examples}

The first example shows that the truncated cubic measures may fail to converge at a fixed threshold. In the second example, both~$A_K(\delta)$ and~$\mathcal L_\delta(K)$ tend to zero arbitrarily slowly. In each construction we verify the jump formula by summing the entropy productions of piecewise constant fields.

Both examples use a layer in which the field returns to its initial state. Work in~$\Omega=(-1,1)\times(0,1)$ with coordinates~$(t,y)$ and set~$f(u)=\sqrt{1-u^2}$. A field~$m=(u,f(u))$ is divergence-free exactly when~$u_t+f(u)_y=0$. Fix~$c\in(0,1)$ and take~$a>0$ small enough that~$c\pm a$ lie in a fixed compact subinterval of~$(0,1)$. In a layer of thickness~$T$ write~$\tau$ for time measured from its lower end. The three jumps~$c\to c+a\to c-a\to c$ have speeds
\begin{equation*}
 s_1=\frac{f(c+a)-f(c)}a,\qquad
 s_2=\frac{f(c+a)-f(c-a)}{2a},\qquad
 s_3=\frac{f(c)-f(c-a)}a\,.
\end{equation*}
Strict concavity gives~$s_1<s_2<s_3$, and~$s_2=(s_1+s_3)/2$. The difference~$s_3-s_1$ is comparable to~$a$. Set~$L=(s_3-s_1)T/2$.

For~$0<\tau<T/2$ start three lines~$y=kL+s_i\tau$ from each~$kL$, $k\in\mathbb Z$. Put~$u=c+a$ between the first two and~$u=c-a$ between the last two, with~$u=c$ elsewhere. The fans have disjoint interiors. At the middle time the trace is a square wave with each state occupying half the period. Put~$y_0=(s_1+s_2)T/4$, the center of a positive interval, and define the second half by
\begin{equation*}
 u(\tau,y)=u(T-\tau,2y_0-y)\,.
\end{equation*}
This reflection preserves speeds and interchanges left and right states. The middle traces match by symmetry, and the two outer traces are~$c$ in local~$L^1(dy)$. Construct the wave on the whole line before restricting it to~$0<y<1$.

Each line has normal proportional to~$(-s_i,1)$, so~$[m]\cdot n=0$. In a strip of unit width the total length is at most~$C(T+T/L)\le C'/a$ for~$T\le1$, because the speeds are bounded and at most~$C(1+1/L)$ lines of each family meet the strip. By~\eqref{eq:jumpbound} the variation of a~$C^{1,1}$ entropy production in one layer is at most~$C_\Phi a^2$.

Let~$F_j$ be the deviation from~$m_+=(c,f(c))$ on a layer of amplitude~$a_j$, extended by zero off that layer. We have~$\|F_j\|_\infty\le Ca_j$ and the local~$BV$ variation is uniformly bounded, since the layer-end traces vanish. For disjoint layers and any collection~$\mathcal J$ of indices, on a fixed compact interior set~$K$ we have
\begin{equation}\label{eq:tail}
 \frac1{|h|}\int_K\left|\Delta_h\sum_{j\in\mathcal J}F_j\right|^3\dd x
 \le C_K\sum_{j\in\mathcal J}a_j^2\,
\end{equation}
for all sufficiently small~$h$. Indeed at most two terms contribute to an increment. For each one, use the squared sup norm and the~$BV$ translation bound on a fixed enlargement of~$K$.

\begin{proposition}\label{prop:atom}
For each fixed~$0<\delta<2$ there is a field satisfying~\eqref{eq:eikonal} with finite, concentrated entropy productions for which the measures
\begin{equation*}
 h^{-1}\ind_{\{|\Delta_{h\ex}m|\le\delta\}}|\Delta_{h\ex}m|^3\dd x,\qquad
 \ex=(1,0),\quad h\downarrow0\,,
\end{equation*}
have no local weak limit.
\end{proposition}
\begin{proof}
Choose~$c=\sqrt{1-\delta^2/4}$ and~$m_-=(c,-f(c))$. Use~$m_-$ on~$t<0$ and the upper semicircle on~$t>0$. Choose~$\eps>0$ so that the upper arc over~$[c-\eps,c+\eps]\subset(0,1)$ has diameter less than~$\delta$ and satisfies
\begin{equation}\label{eq:57}
 |(u,f(u))-m_-|\le\delta\quad\Longleftrightarrow\quad u\ge c
 \qquad(|u-c|\le\eps)\,.
\end{equation}
Indeed the squared distance~$2-2cu+2f(c)f(u)$ has value~$\delta^2$ and derivative~$-4c<0$ at~$c$.

Set~$r_j=2^{-j^2}$ for~$j\ge1$. Take~$u=c$ on~$t>r_1$ and on odd layers~$r_{j+1}<t<r_j$. On each even layer use the preceding construction with~$a_j=\eps 2^{-j}$ and~$T=r_j-r_{j+1}$. As~$t\downarrow0$ the field tends essentially uniformly to~$m_+$. Across~$t=0$ the first components agree. Replacing the upper field on~$(0,r_N)$ by~$m_+$ gives finite piecewise constant divergence-free fields. Their entropy productions are the jump on~$t=0$ and those of the retained layers. The total variations of the omitted layers are bounded by~$C_\Phi\sum_{j\ge N}a_j^2\to0$. Passing to the limit in distributions and in measure norm verifies all the stated assumptions for the field itself.

Take~$\eta\in C_c^\infty(\Omega)$ nonnegative with~$D_\eta=\int\eta(0,y)\dd y>0$. On the crossing strip~$-h<t<0$ the cubic weight tends uniformly to~$\delta^3$, but the indicator retains the condition~$u(t+h,y)\ge c$. At~$h=r_j$ all thinner layers occupy a relative thickness~$r_{j+1}/r_j\to0$. The odd layer admits all points. On an even layer the proportion with negative deviation is
\begin{equation*}
 \frac2{LT}\int_0^{T/2}(s_3-s_2)\tau\dd\tau
 =\frac{s_3-s_2}{2(s_3-s_1)}=\frac14\,.
\end{equation*}
Replacing~$\eta(t,y)$ by~$\eta(0,y)$ and freezing the latter on each period costs~$O_\eta(h+L)$ in the normalized integral. The two crossing contributions thus tend to~$\delta^3D_\eta$ and~$3\delta^3D_\eta/4$.

On the same side of the interface the cutoff has no effect. A common limit for this part follows by subtracting the untruncated crossing limit~$\delta^3D_\eta$ from~\eqref{eq:51}. We also verify it directly. For finite sums of upper layers the untruncated cubic integrals divided by~$h$ converge by the straight-strip computation, since the vertex regions have area~$O_N(h^2)$. Apply the reverse triangle inequality to their cube roots in~$L^3(\eta\dd x)$ with increments divided by~$h^{1/3}$. By~\eqref{eq:tail} the tail error is at most~$C_\eta(\sum_{j\ge N}a_j^2)^{1/3}$. The crossing-strip contribution for the upper deviation extended by zero is~$o(1)$ by uniform convergence to~$m_+$. Thus the same-side part has a common limit, and the two limits of the tested measures differ by~$\delta^3D_\eta/4$.
\end{proof}

\begin{proposition}\label{prop:slow}
Given any positive function~$w(\delta)\to0$ as~$\delta\downarrow0$, there exist a single field satisfying~\eqref{eq:eikonal} with finite, concentrated entropy productions, a smooth subdomain~$U\Subset\Omega$ and a compact rectangle~$K\subset U$ such that
\begin{equation}\label{eq:61}
 A_K(\delta),\,\mathcal L_\delta(K)\longrightarrow0,\qquad
 \frac{\min\{A_K(\delta),\mathcal L_\delta(K)\}}{w(\delta)}
 \longrightarrow+\infty\,.
\end{equation}
The field lies in~$B^{1/3}_{3,\infty}(U)$ and fails to belong to~$B^{1/p}_{p,\infty}$ in any neighborhood of~$K$ for every~$1\le p<3$. Here~$B^1_{1,\infty}$ is defined using second differences.
\end{proposition}
\begin{proof}
Set~$c=1/2$ and use the same constant background~$m_+$ on both sides of~$t=0$. Take
\begin{equation*}
 U=B_{3/8}((0,1/2)),\qquad
 K=[-1/4,1/4]\times[1/4,3/4],\qquad W=1/2\,.
\end{equation*}
Choose a strictly decreasing sequence of amplitudes~$a_n$ such that
\begin{equation*}
 0<a_n\le\min\left\{\frac{1}{16},2^{-n^2}\right\},\qquad
 \sup_{0<s\le3a_n}w(s)\le2^{-2n}\,,
 \qquad N_n=\lceil 2^{-n}/a_n^2\rceil\,.
\end{equation*}
Partition the successive layers~$(2^{-j-1},2^{-j})$, $j=2,3,\ldots$, into consecutive blocks of sizes~$N_1,N_2,\ldots$. Use amplitude~$a_n$ on every layer of block~$n$, adjusting the period to the thickness of that layer.

On~$|u-c|\le1/16$ one has~$1\le-f''(u)\le2$ and~$|(\arccos u)'|<3/2$. Consequently for amplitude~$a$,
\begin{equation*}
 a\le s_3-s_1\le2a,\qquad \frac{aT}{2}\le L\le aT,\qquad \ell\le2\beta<3a\,.
\end{equation*}
Since~$\sum_n N_na_n^2\le\sum_n(2^{-n}+a_n^2)<\infty$, approximation by finitely many layers again proves the assertion about entropy productions. There is no jump or additional source at~$t=0$. For the deviation~$F_{>N}$ from blocks after~$N$, estimate~\eqref{eq:tail} gives
\begin{equation}\label{eq:62}
 \sup_{0<|h|<h_0}\frac1{|h|}\int_U|\Delta_h F_{>N}|^3\dd x
 \le C\sum_{n>N}N_na_n^2\,,
\end{equation}
where~$h_0$ is fixed by the distance to the boundary. Taking~$N=0$ gives the critical Besov bound. If~$\delta<\min_{1\le i\le N}(a_i-a_{i+1})$, a nonzero increment of size at most~$\delta$ cannot have an endpoint with first component~$c\pm a_i$ for~$i\le N$. Indeed, identical first components give identical states, and distinct ones in this comparison are separated by at least the displayed minimum. Thus~\eqref{eq:62} gives~$A_K(\delta)\to0$. The directly verified jump formula gives~\eqref{eq:32}, so~\eqref{eq:58} applies and yields~$\mathcal L_\delta(K)\to0$ as well.

Translate in direction~$\ey=(0,1)$. At every time inside a layer except the middle seam the spatial slice has a middle jump of size at least~$2a$ in each period. In the open interval of width~$W$ there are at least~$W/L-1\ge W/(2L)$ such jumps. For a fixed slice and sufficiently small positive translations, each jump contributes a disjoint interval of the translation length. If~$\delta\ge3a$, the cutoff admits all of them. By Fatou's lemma, the contribution of each such layer to the lower limit of the directional quotient is at least
\begin{equation*}
 T(2a)^3\,\frac{W}{2L}\ge4Wa^2\,.
\end{equation*}
The lengths of these lines dominate their time projections, so~\eqref{eq:59} gives at least~$4Wa^2/6$ per layer for~$\mathcal L_\delta(K)$. When~$3a_{n+1}\le\delta\le3a_n$, block~$n+1$ alone gives
\begin{equation*}
 \min\{A_K(\delta),\mathcal L_\delta(K)\}\ge (4W/6)2^{-(n+1)},
 \qquad w(\delta)\le2^{-2n}\,.
\end{equation*}
This proves the full limit in~\eqref{eq:61}.

Replacing the cube by the power~$p$ in the slice estimate gives the following lower bound for the untruncated quotient from block~$n$
\begin{equation*}
 2^{p-1}W N_na_n^{p-1}\ge2^{p-1}W2^{-n}a_n^{p-3}\,.
\end{equation*}
For every~$p<3$, the right-hand side tends to infinity as~$n\to\infty$. For~$p=1$, the second-difference definition of~$B^1_{1,\infty}$ gives the same obstruction. Each isolated jump on a fixed slice contributes two disjoint intervals of one step each in the second difference, both with modulus equal to the jump size. The lower bound doubles.
\end{proof}

\appendix
\section{Identification by Fourier tests}\label{sec:fourier}

Assume in this appendix that every~$C^2$ entropy production is a finite measure on~$\Omega$. We give an alternative proof of Proposition~\ref{prop:angle} in Sect.~\ref{sec:polar} by deriving convergence in total variation from~\eqref{eq:11}. The argument also applies on relatively compact subdomains. We extend~$m$ by zero to define~$v_r$ and~$c_r$ everywhere and use the convolution identities only on compact subsets of~$\Omega$.

The entropy space is a closed subspace of~$C^2(\Sone;\R^2)$. The map~$\Phi\mapsto\muf$ has closed graph into the finite measures with their total variation norm by distributional convergence. Thus
\begin{equation}\label{eq:4}
 \|\muf\|_{\MM(\Omega)}\le C_m\|\Phi\|_{C^2}\,.
\end{equation}
This is a uniform bound on the norms of individual productions.

\begin{lemma}\label{lem:tv}
For every smooth entropy, with the coefficient~$b$ of Lemma~\ref{lem:frozen},
\begin{equation}\label{eq:12}
 \|(\muf-b(c_r)\cdot M)\res D\|_{\MM(\Omega)}\longrightarrow0\,.
\end{equation}
\end{lemma}
\begin{proof}
First fix a compact~$K\subset D$. Set~$\sigma=|\muf|+\nu$, $f=d\muf/d\sigma$, $p=dM/d\sigma$, $\sigma_K=\sigma\res K$ and~$S_r=\rho_r*\sigma_K$. For~$g=f,p$ let~$g_r=((g\sigma_K)*\rho_r)/S_r$ where~$S_r>0$ and zero elsewhere. Then
\begin{equation*}
 \int_K\int\rho_r(x-y)|g(y)-g_r(x)|\dd x\dd\sigma(y)=o(1)\,.
\end{equation*}
For continuous~$g$ the points compared are at most~$2r$ apart. Approximation by continuous functions in~$L^1(\sigma_K)$ costs at most twice the approximation error, by integrating the defining kernel.

For~$\sigma_K$-almost every~$y$, the mean oscillation estimate used in~\eqref{eq:41} gives
\begin{equation*}
 \sup_{|x-y|\le r}|b(c_r(y))-b(c_r(x))|\longrightarrow0\,.
\end{equation*}
We may therefore replace the coefficient at~$y$ by the one at~$x$ in the joint integral at cost~$o(1)$. It follows that
\begin{align*}
 \|(\muf-b(c_r)\cdot M)\res K\|
 &\le o(1)+\int|f_r(x)-b(c_r(x))\cdot p_r(x)|S_r(x)\dd x\\
 &\le o(1)+C_\Phi\int_{N_r(K)}Q_r\dd x
              +C_\Phi\sigma(N_{2r}(K)\setminus K)\,.
\end{align*}
The last term bounds the cost of replacing the restricted convolutions by the full ones on~$N_r(K)$ before applying~\eqref{eq:11}. It tends to zero by continuity from above, and the other error tends to zero by~\eqref{eq:7}. On~$D\setminus K$ the error measure is bounded in variation by~$C_\Phi\sigma(D\setminus K)$. Inner regularity proves~\eqref{eq:12}.
\end{proof}

\begin{proof}[Alternative proof of Proposition~\ref{prop:angle}]
For~$n\ge2$, let~$a_n(\theta)=e^{in\theta}/(in)$ and treat the real and imaginary parts separately. The first harmonic is absent, and the mean-zero primitives are uniformly bounded in~$C^2$. Write~$\mu_n$ for the productions, so~$\mu_2=\mu_A+i\mu_B$. Recall~$u(c)=(\cos 2c,\sin 2c)$. With~$p=dM/d\nu$ let~$X_r=u(c_r)\cdot p$ and~$Y_r=Ru(c_r)\cdot p$. Lemma~\ref{lem:tv} yields
\begin{equation}\label{eq:13}
 \left\|\left(\mu_n-e^{inc_r}\left(X_r+\frac{in}2Y_r\right)\nu\right)\res D\right\|\longrightarrow0\,.
\end{equation}
For each fixed~$n$,~\eqref{eq:4} implies~$\limsup_{r\downarrow0}\int_D|Y_r|\dd\nu\le2C/n$. Now let~$n\to\infty$. The constant in~\eqref{eq:11} may grow with~$n$, since that estimate was used before the frequency limit.

The identity~$p_1+ip_2=e^{2ic_r}(X_r+iY_r)$ and~\eqref{eq:13} for~$n=3$ give~$\|(\mu_3-e^{ic_r}\mu_2)\res D\|\to0$. As~$|\mu_2|=\nu$, the directions~$e^{ic_r}$ are Cauchy in~$L^1(\nu\res D)$. Call their limit~$e^{i\theta_*}$. Equation~\eqref{eq:3} gives the same convergence for~$v_r$ in vector form. Since~$Y_r\to0$, $p=\pm u(\theta_*)$ at~$\nu$-almost every point of~$D$. With~$q_0=(u(\theta_*)\cdot p)\nu\res D$, passing to the limit in~\eqref{eq:12} gives~\eqref{eq:10}. Angular mollification and~\eqref{eq:4} extend it to all~$C^2$ entropies.
\end{proof}

\section{A proof by pairing the angular variations}\label{sec:pair}

Under the hypotheses of Theorem~\ref{thm:A}, we give a second proof that~$q=0$. We pair the curves of Sect.~\ref{sec:flows} over the same point and compare their angular variations by one-sided differentiation in time.

Choose a compact~$K\subset D$ with~$|q|(K)>0$, $|z_*|<a_0/2$ and~$dq/d|q|=-1$ there as in Sect.~\ref{sec:exclude}, without choosing a sequence of radii with uniform convergence on~$K$. Take~$\zeta=1$ near~$K\times[-a_0/2,a_0/2]$. In the notation of~\eqref{eq:22}, the variation identity~\eqref{eq:vertical} gives
\begin{equation}\label{eq:23}
 \int (t\mapsto(t,y_\gamma(t)))\pp
 \big(\ind_K(t,y_\gamma(t))L_\gamma(dt)\big)\dd\omega_P(\gamma)
 =|q|\res K\,.
\end{equation}
For~$\omega_P$-almost every curve and~$L_\gamma$-almost every time marked over~$K$, the label is~$z_*(t,y_\gamma(t))$ and~$dN_\gamma/dL_\gamma=-\epsilon_P$. Indeed, on the selected graph the positive measure~$L_\gamma+\epsilon_P N_\gamma$ integrates to zero by~\eqref{eq:vertical}. Such times are free of atoms by the level-set argument following~\eqref{eq:46}. In particular, endpoints do not carry marked mass.

Disintegrate the two finite measures on~$(\gamma,t)$ in~\eqref{eq:23} over the common projection and integrate the products of their conditional probabilities against~$|q|\res K$. These finite measures live on the standard Borel path and time space~$C([0,1];\R^3)\times\R$. The projection~$(\gamma,t)\mapsto(t,y_\gamma(t))$ is Borel on~$t\in I_\gamma$ by the evaluation property used in Lemma~\ref{lem:nocross}. The restricted measures in~\eqref{eq:23} are carried by this set, so their conditional probabilities are defined over the common marginal. The resulting measure~$\Pi$ has the two prescribed marginals. Its pairs meet at a common interior time~$t$ with the same angular label. Their path marginals are absolutely continuous with respect to~$\omega_H,\omega_E$. Lemma~\ref{lem:nocross} thus gives~\eqref{eq:24} for~$\Pi$-almost every pair.

We can also obtain the sets of full measure in Lemma~\ref{lem:nocross} by a countable selection. For each interval~$[r,R_1]$ with rational endpoints and each~$d_0\in\mathbb Q$, select a countable family of the admissible~$H$ curves approaching the upper envelope at every rational time. The common Lipschitz bound gives the same supremum everywhere. Exclude the exceptional~$E$ curves for this countable family using the strip estimate in the proof of Lemma~\ref{lem:nocross}. A countable union over all rational choices still gives a null set. Any subsequent first contact after a strict separation belongs to one of the same finite-length graphs.

\paragraph{Left-hand variation.}
For~$\Pi$-almost every pair and all sufficiently small~$u>0$, apart from the countably many plateau times~$t-u$,
\begin{equation}\label{eq:25}
 \begin{aligned}
 s_H(t-u)-s_H(t)&\ge\frac{1}{2} L_H((t-u,t)),\\
 s_E(t)-s_E(t-u)&\ge\frac{1}{2} L_E((t-u,t))\,.
 \end{aligned}
\end{equation}
Here~$L_P$ denotes the measure on the selected curve. To justify the one-sided limit, let~$L$ be a finite positive measure on the line. The uncentered interval maximal operator has a weak~$(1,1)$ estimate for~$L$. For a compact subset of a level set choose a finite open interval cover witnessing the level and delete redundant intervals. The remaining intervals overlap at most twice, since among three intervals with a common point one is covered by the other two after contained intervals are removed. Summation and inner regularity give the estimate with constant two. Continuous approximation now gives differentiation of~$L^1(L)$ functions along all shrinking open intervals containing the point. At non-atoms one can decrease~$(t-u,t+\eta)$ to~$(t-u,t]$ and remove the endpoint. Apply this to~$dN_\gamma/dL_\gamma$ using~\eqref{eq:23}. At endpoints with single preimages the signed variation on the open interval is the change of~$S$. Intervals of zero mass have zero signed change as well. This proves~\eqref{eq:25}.

Recall~$Z=\{x:|z(x)|\ge b\}$. Set~$\mathcal B_P(u)=\ind_Z(u,y_P(u))$. By~\eqref{eq:24}, the integral of~$y_H'-y_E'$ from~$t-h$ to~$t$ is nonpositive. By~\eqref{eq:25}, equality of the final labels and the derivative bound for the tangent, the contribution from the first half controls the angular variation on the last half. On the second half the signed tangent difference is nonnegative. The velocity errors are bounded by~$2V\mathcal B_P$. Thus
\begin{equation}\label{eq:26}
 h\big[L_H((t-h/2,t))+L_E((t-h/2,t))\big]
 \le8V\int_{t-h}^t(\mathcal B_H+\mathcal B_E)(u)\dd u\,.
\end{equation}

\paragraph{Selection at each scale.}
For~$d_*=2\sin((b-a_0/2)/2)$, set
\begin{equation*}
 K_h=\{x\in K:|v_h(x)-Rv(z_*(x))|<d_*/2\}\,.
\end{equation*}
By~\eqref{eq:10}, $|q|(K\setminus K_h)\to0$. For every fixed~$C_0>0$,
\begin{equation}\label{eq:27}
 |Z\cap N_{C_0h}(K_h)|=o(h)\,.
\end{equation}
For each point of this set choose~$x_0\in K_h$ at distance less than~$(C_0+1)h$. The lower bound~$|m(x)-v_h(x_0)|\ge d_*/2$ and Jensen's inequality bound its indicator by~$ChQ_{(C_0+2)h}(x)$ on~$N_{C_0h}(K)$. Apply~\eqref{eq:7} to the fixed compact~$K$.

Keep pairs with base point in~$K_h$ whose lifetimes contain~$[t-h,t]$ in their interiors and for which~\eqref{eq:26} holds. Their mass tends to~$|q|(K)$ by the marginal identity and dominated convergence for the last two conditions. On each such pair at least one curve satisfies~\eqref{eq:28}. For that family count all marks satisfying~\eqref{eq:28} with base point in~$K_h$. Each half-open cell of length~$h/2$ is controlled by the last such mark or an increasing sequence tending to the supremum, as in Lemma~\ref{lem:chords}. The two marginal bounds and~\eqref{eq:21} give a total mass at most
\begin{equation*}
 \frac{64V|I|}{h}\big|Z\cap N_{\sqrt{1+V^2}\,h}(K_h)\big|=o(1)\,.
\end{equation*}
This contradicts~$|q|(K)>0$ and completes the alternative proof.

\section*{Funding}
\noindent The work of Zhong Tan was supported in part by the National Natural Science Foundation of China (No.~12231016).

\smallskip
\noindent The work of Yucong Wang was supported in part by the National Natural Science Foundation of China (No.~12501290), the Science and Technology Innovation Program of Hunan Province \mbox{(No.~2026RC3168)}, the Natural Science Foundation of Hunan Province (No.~2025JJ60068), the Scientific Research Fund of the Hunan Provincial Education Department (No.~25B0150), the 111~Project (No.~D23017), and the Program for Science and Technology Innovative Research Teams in Higher Educational Institutions of Hunan Province, China.

\smallskip
\noindent The work of Yunshun Wu was supported by the National Natural Science Foundation of China (Nos.~12661045 and~12361046), the Natural Science Research Project of the Guizhou Provincial Department of Education (No.~QJJ [2023] 011), and the Guizhou Provincial Basic Research Program General Project (No.~QianKeHeJiChu MS[2026]456).

\section*{Use of artificial intelligence}
\noindent
We asked OpenAI Codex to examine the small-angle estimate of Lamy and Marconi at the critical exponent and to test whether truncated cubic increments detect diffuse entropy production. Codex proposed and developed substantial parts of the proofs, including the fourth-order localization estimate, the recovery of the direction from two angular harmonics, and the comparison of ordered curves. It also helped derive the directional limit and construct the two examples on truncation. Codex derived the regularity criterion and constructed the counterexample for a single prescribed entropy. We used Codex to search the literature and check the arguments. Codex drafted the English manuscript and prepared the \LaTeX{} source. Yunshun Wu revised parts of the draft, and we used Codex for further revisions.

\phantomsection

\bigskip
\begingroup
\small
\setlength{\parindent}{0pt}
\begin{samepage}
\textbf{Zhong Tan}\\
School of Mathematical Sciences, Xiamen University, Xiamen 361005, China\\
\href{mailto:tan85@xmu.edu.cn}{\texttt{tan85@xmu.edu.cn}}
\end{samepage}

\bigskip
\begin{samepage}
\textbf{Yucong Wang} \textit{(corresponding author)}\\
School of Mathematics and Computational Science, Xiangtan University, Xiangtan 411105, China\\
Hunan Research Center of the Basic Discipline, Fundamental Algorithmic Theory and Novel Computational Methods, Xiangtan University, Xiangtan 411105, China\\
\href{mailto:yucongwang666@163.com}{\texttt{yucongwang666@163.com}}
\end{samepage}

\bigskip
\begin{samepage}
\textbf{Yunshun Wu}\\
School of Mathematical Sciences, Guizhou Normal University, Guiyang 550025, China\\
\href{mailto:wuyunshun1979@163.com}{\texttt{wuyunshun1979@163.com}}
\end{samepage}
\endgroup
\end{document}